\documentclass[11pt,reqno]{amsart}
\usepackage[letterpaper,margin=1in]{geometry}
\usepackage{amsmath,amssymb,amsthm,mathtools}
\usepackage[T1]{fontenc}
\usepackage{lmodern,enumitem}
\usepackage{xcolor}
\usepackage[colorlinks=true,linkcolor=blue!55!black,citecolor=blue!55!black, urlcolor=blue!55!black,bookmarksdepth=2]{hyperref}
\usepackage{upgreek}

\mathtoolsset{showonlyrefs}

\DeclareMathAlphabet{\mathscr}{OT1}{pzc}{m}{it}
\newcommand{\R}{\mathbb R}
\newcommand{\eps}{\varepsilon}

\newtheorem{theorem}{Theorem}[section]\newtheorem{lemma}[theorem]{Lemma}
\newtheorem{proposition}[theorem]{Proposition}
\theoremstyle{definition}
\theoremstyle{remark}\newtheorem{remark}[theorem]{Remark}
\numberwithin{equation}{section}
\allowdisplaybreaks[2]
\hypersetup{pdftitle={Orbital stability of solitary Camassa-Holm cuspons}}

\newcommand{\dd}{\,dx}
\newcommand{\ds}{\,ds}
\newcommand{\deta}{\,d\eta}
\newcommand{\nH}[1]{\lVert #1\rVert_{H^1}}
\newcommand{\nL}[2]{\lVert #1\rVert_{L^{#2}}}
\newcommand{\sing}{\mathrm{s}}
\DeclareMathOperator{\sgn}{sgn}

\title[Orbital stability of cuspons]{Orbital stability of Camassa-Holm cuspons}
\author[J.M. Palacios]{Jos\'e M. Palacios}
\address{EPFL SB MATH PDE, B\^atiment MA, Station 8, CH-1015 Lausanne}
\email{jose.palaciosarmesto@epfl.ch}
\date{}
\thanks{
J.M.P. was supported by the Swiss National Science Foundation grant 225701.
}

\begin{document}

\begin{abstract}
Cuspons are examples of bounded solitary waves whose spatial derivative is unbounded, hence exhibiting wave breaking at every time, while their spatial derivative remains in $L^2(\R)$. We prove orbital stability in $H^1(\R)$ of the decaying solitary cuspons of the Camassa-Holm equation with linear dispersion parameter $\kappa<0$ and wave speed $c>0$. The result holds for the global conservative flow, including times when energy concentrates in the perturbed solution. The result relies on an extension of the Constantin-Strauss inequality \cite{CS}, from peakons to cuspons, that characterizes the cuspon as the unique profile, up to translation, attaining equality for a prescribed positive maximum. As far as the author knows, this is the very first result on the stability of cuspons.
\end{abstract}

\maketitle

\tableofcontents


\section{Introduction}

Camassa and Holm \cite{CH} derived the equation
\begin{align}\label{eq:ch}
  u_t-u_{txx}+2\kappa u_x+3u u_x
  =2u_xu_{xx}+u u_{xxx}, \qquad x\in\R,
\end{align}
as a model for the unidirectional propagation of shallow water waves over a flat bottom. Their derivation starts from the Green-Naghdi equations in Hamiltonian form and uses an asymptotic expansion that preserves the Hamiltonian structure. They also showed that equation \eqref{eq:ch} is completely integrable (see \cite{CH}), and among its conserved quantities along sufficiently regular solutions, we have the energy and the cubic Hamiltonian, which are given respectively by
\[
  E(v)=\int_{\R}(v^2+v_x^2)\dd=\nH{v}^2, \qquad
  F(v)=\int_{\R}(v^3+v v_x^2+2\kappa v^2)\dd .
\]
These quantities enter the Hamiltonian formulation of \eqref{eq:ch}, which for smooth solutions takes the form
\[
  \partial_t E'(u)=-\partial_x F'(u),
\]
where the primes denote variational derivatives.

Originally, equation \eqref{eq:ch} attracted significant attention due to the existence, when $\kappa=0$, of peaked solitary wave solutions of the form $u(t,x)=ce^{-|x-ct|}$, known as peakons. The peakon has a corner at its crest which is reminiscent of the highest Stokes wave, whose free surface forms an interior angle of $120^\circ$ at the crest. Constantin and Strauss \cite{CS} used the two conserved quantities introduced above to prove orbital stability of the peakon in $H^1(\R)$, and Molinet \cite{MolinetCH} later proved its asymptotic stability in the class of solutions whose initial momentum density is a nonnegative finite measure.

In this work we study cuspon solutions that arise when $\kappa<0$. Cuspons are examples of bounded solutions whose spatial derivative, in contrast to that of a peakon, is unbounded near the crest while remaining square integrable. More specifically, for each speed $c>0$, equation \eqref{eq:ch} admits a solitary wave solution $u(t,x)=\phi_c(x-ct)$, where $\phi_c$ is continuous and even, with $\phi_c(0)=c$. On $(0,\infty)$ the profile decreases strictly to zero and, away from the origin, it is smooth and satisfies
\begin{align}\label{eq:first}
  (c-\phi_c)(\phi_c')^2=\phi_c^2(c-2\kappa-\phi_c).
\end{align}
At the crest, $\phi_c'$ tends to $+\infty$ from the left and to $-\infty$ from the right. More precisely, as shown in Section~\ref{sec:profile}, $c-\phi_c(x)$ is of order $|x|^{2/3}$ near the origin, whereas $|\phi_c'(x)|$ behaves like $|x|^{-1/3}$. In particular, as mentioned before, the derivative is square integrable near the cusp, which, along with the decay of $\phi_c$ and $\phi_c'$ at infinity, implies that $\phi_c\in H^1(\R)$.

This peculiar singular behavior of $\phi_c(x)$ near its crest also appears in a classical example from water-wave theory. Indeed, in Gerstner's limiting periodic gravity wave in deep water, the free surface is a cycloid, and the drop in elevation from the crest follows the same $2/3$ power law, with distance measured horizontally (see \cite{ConstantinGerstner}). For the limiting Stokes wave in deep water, Locke and Pelinovsky
\cite{LockePelinovskyBabenko} recovered the same $2/3$ power law from Babenko's equation, with distance from the crest measured in the conformal coordinate. They also obtained this exponent for cusped periodic traveling waves of an extended Hunter-Saxton equation, which they use as a local model for shallow water waves (see \cite{LockePelinovsky}).

For the Camassa-Holm equation itself, Ferreira, Kraenkel and Zenchuk \cite{FKZ} showed that, after interacting with a smooth soliton, a cuspon recovers its shape and speed up to a shift in position. This result suggests studying the stability properties of the cuspon, namely whether a solution starting close to the cuspon in the energy norm remains close to a translate of it for all time.

To address this question, we use the conservative flow constructed by Holden and Raynaud \cite{HR}. This flow keeps track of the full energy of the perturbed solution by evolving both the velocity $u$ and its energy measure $\mu$ (see Section \ref{sec:conservation} for an extended discussion), and it depends continuously on the initial condition $(u_0,\mu_0)$ with respect to the metric $d_{\mathcal D}$ on such pairs (see \cite{HR}). Our main result is the orbital stability of cuspons in $H^1(\R)$ for this flow, even at times when part of the energy of the perturbed solution is concentrated on a set of Lebesgue measure zero.

\begin{theorem}\label{thm:stability}
Fix $\kappa<0$ and $c>0$. Given $\eps>0$, there exists $\delta>0$ such that, for every initial condition $u_0\in H^1(\R)$ with $\inf_{z\in\R}\nH{u_0-\phi_c(\cdot-z)}<\delta$, the corresponding conservative solution of \eqref{eq:ch} satisfies
\begin{align}\label{eq:orbital}
  \sup_{t\ge0} \inf_{z\in\R}  \nH{u(t)-\phi_c(\cdot-z)} < \eps .
\end{align}
For sufficiently small $\delta$, the maximum of $u(t)$ is positive and is attained for every $t\ge0$. Moreover, the bound in \eqref{eq:orbital} holds with $z$ chosen at each time to be any point where $u(t,z)=\max_{x\in\R}u(t,x)$.
\end{theorem}

To the best of the author's knowledge, this is the very first proof of orbital stability for cuspons. Notice that the case $\kappa>0$, $c<0$ follows by reflection (see Remark  \ref{rem:background} below). It is also worth to point out that for the particular choice $\kappa=-3c/2$, the cuspon profile has the explicit closed form
\begin{align}\label{eq:explicit}
  \phi_c(x) = c \, \frac{(1-q(x))^2}{1+q(x)+q(x)^2},    \qquad q(x) = \tanh^{2/3} \! \left( \frac{|x|}{2} \right).
\end{align}
In Section  \ref{sec:profile} we verify this formula using the profile equation \eqref{eq:first} and show how a change of background relates it to the cuspon of Qiao and Zhang \cite{QZ} for the dispersionless equation.

It is also worth stressing that the solitary cuspon itself provides an example of wave breaking without energy concentration. Indeed, although the moving crest $x=ct$ is a breaking point at every time, the profile evolves by translation and therefore retains the full conserved energy $E(\phi_c)$. We can therefore estimate from the profile how much energy lies near the crest. Indeed, although the slope is unbounded there,
\eqref{eq:cusp} gives that
\[
  \int_{ct-r}^{ct+r} (u^2+u_x^2) \dd = O(r^{1/3})   \quad \text{ as }\quad r\to0.
\]
Thus even though the crest is a point of wave breaking at every time, it carries no point mass of energy. For a perturbed solution, however, the energy carried by the velocity profile $u(t,\cdot)$ at a breaking time may be smaller than the total conserved energy, and the orbital estimate \eqref{eq:orbital} must hold at such times as well.











\subsection{Previous results}

As mentioned in the introduction, Camassa and Holm \cite{CH} derived equation \eqref{eq:ch} as a model for the unidirectional propagation of shallow water waves over a flat bottom, and observed that, when $\kappa=0$, the equation admits peaked solitary waves of the form $u(t,x)=ce^{-|x-ct|}$. We refer to Constantin and Lannes \cite{CL} for a rigorous justification of the Camassa-Holm equation as a shallow-water approximation to the full water-wave equations. We also point out that the peakon is one of several types of weak traveling waves (meaning that they satisfy the equation in the sense of distributions) of equation \eqref{eq:ch}, classified by Lenells in \cite{LenellsCH}, who also described smooth and cusped profiles.

Regarding the stability of these peaked solitary waves, for a peakon of positive speed, Constantin and Molinet \cite{CMSolitons} proved orbital stability by a constrained minimization argument in the class of solutions for which the initial momentum density $m_0=u_0-\partial_x^2u_0$ is a nonnegative finite measure. This sign condition already plays a crucial role in the existence theory, since it gives global weak solutions for initial data in $H^1(\R)$, see \cite{CMWeak}. Using a different approach, Constantin and Strauss \cite{CS} gave a short but clever proof of orbital stability in $H^1(\R)$ combining an estimate of the maximum of the perturbed solution in terms of the energy and the cubic Hamiltonian with the peakon identity $(1-\partial_x^2)\varphi_c=2c\delta_0$. On the other hand, Natali and Pelinovsky \cite{NP} studied the evolution of $u_x(t)$ and showed that a small perturbation initially close both in $H^1$ and in the supremum norm of its derivative can lead to an order-one difference between the spatial derivative of the solution and the peakon in $L^\infty$, even after their peaks are aligned, proving instability in $H^1(\R)\cap W^{1,\infty}(\R)$. Lafortune and Pelinovsky \cite{LPInstability} also established spectral instability for the operator obtained by linearizing about a peakon in the so-called $b$-family equation, acting on $L^2(\R)$, in particular for $b=2$ and $b=3$.

In the case of smooth solitary waves (that occur when $\kappa>0$), Constantin and Strauss \cite{CSSolitons} proved their orbital stability, and El Dika and Molinet \cite{EMSolitary} extended the result to trains of smooth solitary waves with sufficiently large initial separation and increasing speeds. For smooth solitary waves on a constant background, Lafortune and Pelinovsky \cite{LPSmooth} derived a stability criterion for the $b$-family and verified it analytically for $b=2$ and $b=3$, obtaining orbital stability under $H^3$ perturbations. In the peakon case ($\kappa=0$), El Dika and Molinet proved orbital stability first for ordered trains of peakons \cite{EMMulti} and then for configurations that also include antipeakons \cite{EMAnti}.

To pass from orbital to asymptotic stability, Molinet \cite{MolinetCH} proved a Liouville theorem for the dispersionless Camassa-Holm equation ($\kappa=0$). More precisely, a nonzero global solution with nonnegative finite momentum which remains almost localized about a point moving to the right with speed bounded away from zero must itself be a peakon. From this characterization he deduced asymptotic stability of the peakon in the same class of solutions with non-negative momentum density, and then showed the corresponding result for peakon trains as well. He subsequently allowed the negative part of the initial momentum density to lie to the left of its positive part (i.e., with the two parts supported in $(-\infty,x_0]$ and $[x_0,\infty)$ respectively), which also gave asymptotic stability for antipeakon-peakon configurations \cite{MolinetAnti}.

Related stability results hold for two other similar integrable equations with peakons. For example, for the Degasperis-Procesi equation, Lin and Liu \cite{LinLiu} proved orbital stability of the peakon, whereas Molinet \cite{MolinetDP} obtained asymptotic stability for nonnegative finite momentum as a consequence of a rigidity theorem for the $b$-family. Khorbatly and Molinet \cite{KMOrbital} treated orbital stability of the antipeakon-peakon profile, and Khorbatly \cite{KMAsymptotic} later proved its asymptotic stability. For the equation with cubic nonlinearity introduced by Novikov \cite{Novikov}, Liu, Liu and Qu \cite{LLQ} proved orbital stability of the peakon under a nonnegativity assumption on the initial momentum. The first author \cite{PalaciosNovikov} proved asymptotic stability in this class by establishing a rigidity theorem for almost localized solutions (see also \cite{CLWX}). In a subsequent work \cite{PalaciosTrains}, he also proved orbital and asymptotic stability for trains of peakons and removed the sign assumption on the initial momentum from the orbital stability result.

Returning to the Camassa-Holm equation, we point out that a stability result for general $H^1$ perturbations that holds at every time must also account for the possibility of wave breaking, since even for smooth initial data the solution can remain bounded while its slope becomes unbounded in finite time (see \cite{CE,ConstantinG}). We refer to Molinet \cite{MolinetSurvey} for the well-posedness theory on the line and to Guo, Liu, Molinet and Yin \cite{GLMY} for norm inflation in the critical space $H^{3/2}(\R)$. On the other hand, Bressan and Constantin \cite{BC} and Holden and Raynaud \cite{HRCH} constructed global conservative solutions for the dispersionless Camassa-Holm equation, and Bressan, Chen and Zhang \cite{BCZ} subsequently established uniqueness of these solutions by studying the associated characteristic curves. Moreover, Holden and Raynaud's construction for the generalized hyperelastic-rod equation \cite{HR} also covers equation \eqref{eq:ch} with linear dispersion for initial data in $H^1(\R)$. Then, for the same Camassa-Holm equation, Grunert, Holden and Raynaud \cite{GHRNonzero} constructed global conservative solutions for initial data with nonvanishing and possibly distinct limits at $\pm\infty$. In the context of our proof of the stability Theorem \ref{thm:stability}, the conservative formulation is particularly useful since it lets us account for energy that can concentrate at a single point when a wave breaks, as happens, for example, in a peakon-antipeakon collision \cite{GrunertHolden}. For example, by including the energy measure in the conservation laws, Gao, Liu and Wong \cite{GLW} obtained orbital stability of the Camassa-Holm peakon for the global conservative flow, including the breaking times.

Now, regarding cuspons, we refer to Kraenkel and Zenchuk \cite{KZ} for the construction of cusped solitary waves for the Camassa-Holm equation, and to Parkes and Vakhnenko \cite{PV} and Parker \cite{ParkerCuspon} for the further descriptions of their profiles. We also point out that the formula for cuspons found by Qiao and Zhang in \cite{QZ} corresponds precisely to the profile in \eqref{eq:explicit} after a change of unknown (absorbing the constant background). On the other hand, Ivanov, Lyons and Orr \cite{ILO} used the dressing method to study how cuspons interact with smooth solitons. In the periodic setting, Kalisch and Lenells \cite{KL} studied the evolution of cusped waves numerically, and Lenells \cite{LenellsClass} later observed that their computations suggest stability for some of the cusped profiles. In the case of the local shallow-water model mentioned above, Natali, Pelinovsky and Wang \cite{NPW} proved nonlinear instability of the peaked periodic wave under co-periodic perturbations in $H^1_{\mathrm{per}}\cap W^{1,\infty}$. For solitary cuspons, Grunert \cite{GrunertCuspon} described how individual characteristics pass through the cusp, and Galtung and Grunert \cite{GG} proved that a cuspon with decay is a conservative traveling wave. For the stability question treated here, it is worth noting that the cuspon itself lies outside the class of solutions considered by Molinet \cite{MolinetCH} in his asymptotic stability analysis of peakons. Indeed, if $u-u_{xx}$ is a finite measure, then convolution with $\tfrac12 e^{-|x|}$ shows that $u_x$ is bounded, whereas in our case, the slope of the cuspon becomes unbounded at the crest. Theorem  \ref{thm:stability} treats perturbations directly in the energy space, where both the cuspon and the nearby profiles evolve under the conservative flow.











\subsection{Outline of the proof}

Our starting point is the proof of orbital stability for the peakon of the Camassa-Holm equation due to Constantin and Strauss \cite{CS}. Their argument combines a bound on the maximum of the perturbed solution, obtained from the conserved energy and the cubic Hamiltonian, with an exact identity specific to peakons to turn that bound on the maximum into a bound for the $H^1$ distance to the peakon.

To see how said identity arises, take $\kappa=0$ and denote the peakon profile by $\varphi_c(x)=ce^{-|x|}$. Since $\varphi_c''=\varphi_c$ on either side of the origin and $\varphi_c'(0^+)-\varphi_c'(0^-)=-2c$, we obtain that $(1-\partial_x^2)\varphi_c=2c\delta_0$ in the sense of distributions. Then, for the peakon centered at $z$, we have that, for every $v\in H^1(\R)$,
\begin{align}\label{eq:CS-identity}
   \langle v,  \varphi_c(\cdot-z)  \rangle_{H^1} = 2c \, v(z).
\end{align}
Thus, writing $E(v)=\nH{v}^2$ and using that $E(\varphi_c)=2c^2$ along with the previous identity, we can then expand the $H^1$ distance as
\begin{equation}\label{eq:peakon-distance}
  \nH{v - \varphi_c(\cdot - z)}^2 = E(v) - E(\varphi_c)  +  4c \Big(c-v(z)\Big).
\end{equation}
In particular, if $z$ is a point where $v$ attains its maximum $M$, the right-hand side is determined by $E(v)-E(\varphi_c)$ and $M-c$. Then, on the one hand, conservation of energy controls the first quantity. For the second, Constantin and Strauss use the cubic Hamiltonian, which for $\kappa=0$ takes the form $F(v)=\int_{\R}v(v^2+v_x^2)\dd$. More specifically, they show that $F(v)\leq  ME(v)-\frac23M^3$ for $M>0$, which in turn, using that $E(\varphi_c)=2c^2$ and $F(\varphi_c)=\frac43c^3$, implies that
\begin{equation}\label{eq:peakon-height}
   \frac23(M-c)^2(M+2c) \leq M \big (E(v)-E(\varphi_c) \big ) - \big (F(v)-F(\varphi_c) \big ).
\end{equation}
This is their main inequality. Note that, for a solution initially close to $\varphi_c$ in $H^1$, the differences on the right are small and remain so for as long as
$E$ and $F$ are conserved. Moreover, the energy bounds $M$ by Sobolev embedding, so the above estimate forces $M$ to stay close to $c$.
Substituting this bound into \eqref{eq:peakon-distance} then leads to their orbital stability result. We also point out that Gao, Liu, and Wong \cite{GLW} later extended this orbital stability result through wave breaking for the global conservative flow by including the energy concentrated at breaking in the conserved quantities.

Going back to our cuspon case $\phi_c$, with $\kappa<0$, the expansion of $\nH{v-\phi_c(\cdot-z)}^2$ involves the inner product
\begin{align}\label{eq:cuspon-pairing}
  \langle v, \phi_c(\cdot-z) \rangle_{H^1}     = \int_{\R} \big( v(x) \phi_c (x-z)+v_x(x)\phi_c'(x-z)\big)  \dd .
\end{align}
In contrast to \cite{CS} (see Section  \ref{sec:profile}), in this case $\phi_c-\phi_c''$ is nonzero on each open half-line, and hence, a perturbation supported away from $z$ can therefore change this inner product while leaving $v(z)$ fixed (compare to \eqref{eq:CS-identity}). In particular, to control the $H^1$ distance to the cuspon, we need an argument that identifies the profile on both sides of the crest.

We obtain this information about the profile by completing a square in $ME(v)-F(v)$. Then, as in the peakon case, the resulting inequality controls the maximum $M$ in terms of the energy and the cubic Hamiltonian, and the square itself gives the equation satisfied by the limiting profile. Indeed, the choice of square comes from the signed form of \eqref{eq:first}, which on either side of the crest reads
\begin{equation}\label{eq:signed-profile}
  \sqrt{c-\phi_c} \, \phi_c'  =  \pm\phi_c  \sqrt{c - 2\kappa-\phi_c},
\end{equation}
with the positive sign on the left and the negative sign on the right. In Section  \ref{sec:estimates} we replace $\phi_c$ by $v$ and $c$ by $M$ in the identity above, choosing the sign according to the side of a point where $v$ attains its maximum. Then, squaring the difference between the two sides and integrating, we obtain \eqref{eq:square} and hence the inequality $F(v)\leq ME(v)-G(M)$, where $G$ is a strictly convex function whose tangent line at $c$, evaluated at $M$, is given by $ME(\phi_c)-F(\phi_c)$. We stress that the difference between $G$ and this tangent line plays the same role as $\frac23(M-c)^2(M+2c)$ in the peakon argument. In particular, the bounds in \eqref{eq:scalar-bounds} keep $M$ close to $c$ whenever the initial data are close to $\phi_c$, even at times when $E(u(t))<E_0$.

To pass from controlling the maximum to an $H^1$ estimate, we use the integral of the square itself to show that the solution is close in $H^1$ to a translated cuspon. Indeed, we show that this integral is $O(\delta^2)$ uniformly in time when the initial data are within $\delta$ of $\phi_c$ in $H^1$. We may therefore let $\delta\to0$ along a sequence, evaluate each solution at an arbitrary time, and translate a point of maximum to the origin. Then, in Section  \ref{sec:stability} we show that every weak limit satisfies the signed profile equation \eqref{eq:limit} on each half-line (which is the signed profile equation \eqref{eq:signed-profile} with $v$ in place of $\phi_c$). Moreover, local uniform convergence and the convergence of the maxima imply that the limit takes the value $c$ at the origin. With the value at the origin fixed, separation of variables identifies the weak limit with $\phi_c$ on the right half-line by \eqref{eq:inverse} and analogously on the left. Therefore, the limit has energy $E(\phi_c)$, which is also an upper bound for the limsup of the energies of the translated profiles. Then, by weak lower semicontinuity, their energies converge to $E(\phi_c)$, and the weak convergence can therefore be upgraded to strong convergence in $H^1$. In particular, this argument applies throughout the range $\kappa<0$, $c>0$, since in each case the signed form of \eqref{eq:first}, along with the value at the crest, determines the cuspon profile, and hence does not require the explicit formula \eqref{eq:explicit}.
















\subsection{Continuous dependence and orbital stability}
\label{sec:dependence-orbit}

The orbital estimate \eqref{eq:orbital} in Theorem  \ref{thm:stability} controls the distance to the cuspon orbit in $H^1(\R)$ at every time, including times of wave breaking. For conservative solutions, however, the implication
\begin{equation}\label{eq:dependence-implication}
  u_n(0)\to u(0)\quad\text{strongly in} \ \, H^1   \qquad \Longrightarrow  \qquad  u_n(t)\to u(t)\quad\text{strongly in} \ \,  H^1
\end{equation}
can fail even at a fixed time $t>0$. For example, a peakon-antipeakon collision illustrates the loss of continuous dependence in $H^1$ and helps explain how the orbital estimate \eqref{eq:orbital} can hold despite this failure. The comparison shows why the energy of the weak limit matters in the proof. When the weak limit carries the full limiting energy, the energy bound forces the $H^1$ norms to converge, and weak convergence therefore improves to strong convergence.

For an initial profile $u_0\in H^1(\R)$, we prescribe the conservative state $J(u_0)=(u_0,(u_0^2+(\partial_xu_0)^2)\,dx)$. Thus, if $u_{0,n}\to u_0$ strongly in $H^1(\R)$, then by \eqref{eq:functionals}
\[
  E(u_{0,n}) = \nH{u_{0,n}}^2  \longrightarrow \nH{u_0}^2 = E(u_0).
\]
At a later time, however, some of the energy may be concentrated on a set of Lebesgue measure zero. More precisely, by \eqref{eq:mu}, \eqref{eq:EF} and Proposition  \ref{prop:invariants}, we have that
\begin{equation}\label{eq:dependence-total}
  E(u(t)) + \mu_{\sing}(t)(\R) = \mu(t)(\R) = E(u_0).
\end{equation}
The energy measure also enters the topology in which Holden and Raynaud establish continuous dependence \cite{HR}. Indeed, the map $J$ is continuous from $H^1(\R)$ into the space of conservative states equipped with their metric $d_{\mathcal D}$, and the conservative flow is continuous in this metric. Consequently, if $(u_n,\mu_n)$ and $(u,\mu)$ are the solutions with initial states $J(u_{0,n})$ and $J(u_0)$, respectively, then for each fixed $t$ the states $(u_n(t),\mu_n(t))$ converge to $(u(t),\mu(t))$ in $d_{\mathcal D}$. This convergence implies that
\begin{equation}\label{eq:dependence-projection}
  \nL{u_n(t)-u(t)}{\infty} \longrightarrow 0, \qquad \mu_n(t) \stackrel{*}{\rightharpoonup} \mu(t).
\end{equation}

Consider now the symmetric peakon-antipeakon collision for $\kappa=0$. Choose the origin of time so that the pair collides at time $T>0$, and denote its total energy by $E_{\text{pap}}>0$. At the collision time, $u(T,\cdot)=0$ and $\mu(T)=E_{\text{pap}}\delta_0$. To see the effect of a small change in the initial profile, take $u_n(t,x)=u(t-\tau_n,x)$, where $\tau_n\downarrow0$. The explicit solution is continuous in $H^1$ before collision, so $u_n(0)\to u(0)$ strongly in $H^1$, while the $n$th pair collides at $T+\tau_n$. Evaluating \eqref{eq:dependence-projection} at the same time $T$ for all these solutions gives
\[
  \nL{u_n(T)}{\infty} \longrightarrow 0, \qquad   \mu_n(T)\stackrel{*}{\rightharpoonup}E_{\text{pap}}\delta_0 .
\]
Moreover, this uniform convergence, along with the uniform $H^1$ bound from \eqref{eq:dependence-total}, also gives weak convergence of the velocity profiles $u_n(T,\cdot)$ to $u(T,\cdot)=0$ in $H^1(\R)$. Indeed, if $\psi\in C_c^\infty(\R)$, then, integration by parts gives
\begin{align*}
  \big|\langle u_n(T),  \psi\rangle_{H^1} \big|   & = \left| \int_{\R}  u_n(T,x) (\psi-\psi_{xx})(x) \dd \right| \leq \nL{u_n(T)}{\infty}   \,  \|\psi-\psi_{xx}\|_{L^1} \longrightarrow 0 .
\end{align*}
Then, the uniform bound $\nH{u_n(T)}^2\leq E_{\text{pap}}$ from \eqref{eq:dependence-total} allows us to pass to an arbitrary $\psi\in H^1(\R)$. Therefore, we get that  
\[
  u_n(T)\rightharpoonup u(T)=0 \quad \text{ in } \, H^1(\R).
\]
Nevertheless, each approximating pair still carries its entire energy in its velocity at $T$, since its collision occurs later. Consequently, the comparison of energies takes the form
\[
  0\,=\,\nH{u(T)}^2   \, \leq \,  \liminf_{n\to\infty}\nH{u_n(T)}^2  \, = \, \limsup_{n\to\infty}\nH{u_n(T)}^2 \,  = \,  E(u_0)   \, = \,  E_{\text{pap}}.
\]
Note that the first inequality is strict, which explains the failure of \eqref{eq:dependence-implication} in this example.

We now return to the cuspon with $\kappa<0$ and $c>0$ and consider $u_n$ to be the conservative solution with initial profile $u_n(0)  = \phi_c + h_n$, where $\nH{h_n}\to0$, and choose an arbitrary time $t_n\ge0$ for each solution. Note that, at every such time, the velocity profile $u_n (t_n,\cdot)$ belongs to $H^1(\R)$, and even if the energy measure $\mu_n(t_n)$ has a singular part, identity \eqref{eq:dependence-total} gives the difference between the total energy and $\nH{ u_n(t_n, \cdot )}^2$. Allowing $t_n$ to depend on $n$ is essential here, since \eqref{eq:orbital} is uniform over all times.

To see what determines the shape of $u_n(t_n,\cdot)$, write
\[
E_{0,n}  =  E(u_n(0)), \qquad F_{0,n} = F(u_n(0)), \qquad E_c = E(\phi_c) \quad \hbox{ and } \quad F_c  =  F(\phi_c).
\]
First of all, by \eqref{eq:functionals}, we know that $(E_{0,n},F_{0,n})\to(E_c,F_c)$. Now, let $M_n=\sup_{x\in\R}u_n(t_n,x)$, which is positive and attained for all sufficiently large $n$ by Proposition  \ref{prop:height}. Then, for any point $\xi_n$ of maximum, set
\begin{equation}\label{eq:dependence-translate}
  w_n(x)  =  u_n(t_n,x+\xi_n).
\end{equation}
The signed profile equation \eqref{eq:signed-profile} suggests comparing the two sides of that equation for $w_n$, with its own crest height $M_n$ in place of $c$. Accordingly, as in Lemma  \ref{lem:square}, we define the error
\[
  g_n = \sqrt{M_n - w_n}   \, w_n' -  \sigma_0 w_n  \sqrt{M_n - 2 \kappa  - w_n},
\]
where $\sigma_0=1$ on the left of the origin and $\sigma_0=-1$ on the right. In particular, for $w_n=\phi_c$ and $M_n=c$, the two terms in $g_n$ cancel by the signed profile equation \eqref{eq:signed-profile}.

The exact identity \eqref{eq:square} (whose nonnegative right-hand side yields the analogue of the bound $F(u)\leq ME(u)-\tfrac23 M^3$ from \cite{CS}, in which equality holds for a peakon) allows us to control the $L^2$ norm of the error $g_n$ in the signed profile equation in terms of the energy, the cubic Hamiltonian, and the maximum $M_n$. Indeed, with $G$ as in \eqref{eq:G} and $R_c(M)=G(M)-ME_c+F_c$ as in \eqref{eq:tangent}, combining \eqref{eq:square} with \eqref{eq:energy-corrections} we obtain that
\begin{equation}\label{eq:dependence-defects}
  R_c(M_n)+\|g_n\|_{L^2}^2   +\int_{\R}(M_n-u_n(t_n,\cdot))\,d\mu_{n,\sing}(t_n)   =M_n(E_{0,n}-E_c)-(F_{0,n}-F_c),
\end{equation}
where $\mu_{n,\sing}(t_n)$ is the singular part of $\mu_n(t_n)$. Notice that all three terms on the left are nonnegative. In particular, $G'(c)=E_c$ by \eqref{eq:Ec} and $G(c)=cE_c-F_c$ by Lemma  \ref{lem:square}, so $R_c$ is the difference between $G$ and its tangent line at $c$. By the strict convexity in Lemma  \ref{lem:energy}, it vanishes only at $c$. Moreover, $M_n$ is bounded by Sobolev embedding and \eqref{eq:dependence-total}, so the right-hand side of \eqref{eq:dependence-defects} tends to zero. Thus the same identity forces both $M_n\to c$ and $\|g_n\|_{L^2}\to0$, which are the two main conclusions needed in the proof of Lemma  \ref{lem:compact} to identify the weak limit from its crest value and the signed profile equation.

It remains to see why these two conclusions determine the weak limit. As in the proof of Lemma  \ref{lem:compact}, from any subsequence of \eqref{eq:dependence-translate} we may extract a further subsequence converging weakly in $H^1$ and locally uniformly to a function $w$. Since $w_n(0)=M_n\to c$, we have $w(0)=c$. Moreover, on each compact interval $\sqrt{M_n-w_n}$ converges uniformly to $\sqrt{c-w}$, while $w_n'$ converges weakly to $w'$ in $L^2$. Passing to the limit in $g_n$ as in \eqref{eq:limit}, we therefore obtain
\[
  \sqrt{c-w}  \,  w'  =  \sigma_0  w \sqrt{c-2\kappa-w}  \qquad  \text{almost everywhere on} \ \, \R .
\]
This equation rules out a plateau at height $c$, since on $\{w=c\}$ the two sides have absolute values $0$ and $c\sqrt{-2\kappa}$ almost everywhere. Starting from $w(0)=c$, separation of variables on the right now recovers the unique profile given by \eqref{eq:inverse}, and the same argument applies on the left, as shown in Lemma  \ref{lem:compact}. Hence every such weak limit is precisely $\phi_c$.

It is this identification that makes the energy comparison decisive. Indeed, weak lower semicontinuity, translation invariance of the $H^1$ norm, and \eqref{eq:dependence-total} yield
\[
  E_c = \nH{\phi_c}^2  \leq  \liminf_{n\to\infty}  \nH{w_n}^2   \leq  \limsup_{n\to\infty}  \nH{w_n}^2   \leq  \lim_{n\to\infty}E(u_n(0)) = E_c.
\]
Thus the norms converge as well, and by \eqref{eq:dependence-translate}
\[
  u_n(t_n,\cdot+\xi_n)\longrightarrow\phi_c
  \qquad\text{strongly in} \ \, H^1(\R).
\]
In particular, \eqref{eq:dependence-total} also gives $\mu_{n,\sing}(t_n)(\R)=E_{0,n}-\nH{w_n}^2\to0$. Since the times $t_n$ were arbitrary, the singular energy tends to zero uniformly in time as the initial profiles approach the cuspon. Similarly, this strong $H^1$ convergence after translation at arbitrary observation times yields the uniform orbital estimate \eqref{eq:orbital}, even though \eqref{eq:dependence-implication} can fail for general conservative solutions.
















\section{Preliminaries}\label{sec:preliminaries}

\subsection{The conservative flow and its conservation laws}\label{sec:conservation}

The proof of Theorem  \ref{thm:stability} uses both the conservation of the energy and the cubic Hamiltonian. For $v\in H^1(\R)$, these are given by
\begin{equation}\label{eq:functionals}
  E(v)  = \int_{\R}(v^2+v_x^2)\dd =  \nH{v}^2,  \qquad    F(v) =  \int_{\R} (v^3+v v_x^2+2\kappa v^2)  \dd .
\end{equation}
Note that both functionals are finite on $H^1(\R)$ by Sobolev embedding. Moreover, if $u$ is a sufficiently regular solution of \eqref{eq:ch}, for instance $u\in C(I;H^3(\R))\cap C^1(I;H^2(\R))$ on some time interval $I$, then $E(u(t))$ and $F(u(t))$ are constant on $I$. However, to use these conservation laws at every time in the evolution of a perturbed solution, we must allow for the possibility that some of the conserved energy is no longer represented by the velocity profile. Indeed, as a breaking time $T$ is approached, $u(t)$ may converge uniformly to $u(T)$ and $u_x(t)$ weakly in $L^2(\R)$ to $u_x(T)$, while a positive amount of the $L^2$ energy of $u_x(t)$ concentrates in intervals shrinking to a point. In such a case the energy measure at time $T$ has an atom at that point, and its mass is not captured by $E(u(T))$. For example, in the case $\kappa=0$, a symmetric peakon-antipeakon collision illustrates this phenomenon since, at the instant of collision, the profile is identically zero and the conservative solution carries all of its energy at the collision point.

To handle such a possibility, we consider the conservative flow of Holden and Raynaud \cite{HR}, which accounts for this concentration by evolving a pair $(u,\mu)$, where $\mu$ is a finite positive measure whose absolutely continuous part is determined by $u$. More precisely, the energy measure $\mu$ decomposes as
\begin{equation}\label{eq:mu}
  d\mu  = (u^2+u_x^2) \dd + d\mu_{\sing},   \qquad \mu_{\sing} \perp dx.
\end{equation}
Here, the singular part $\mu_{\sing}$ records the energy concentrated on a set of Lebesgue measure zero, as at the collision point in the preceding example. Note that for the initial data in Theorem  \ref{thm:stability}, we prescribe the energy entirely through the initial profile by taking $d\mu_0=(u_0^2+(\partial_x u_0)^2)\dd$. Moreover, along the conservative flow, the singular part $\mu_{\sing}(t)$ vanishes for almost every $t$ (see \cite{HR}). Then, to formulate conservation laws that also hold at times when $\mu_{\sing}(t)$ is nonzero, we must retain the full measure and define
\begin{equation}\label{eq:EF}
  \widetilde E(u,\mu) = \mu(\R),   \qquad   \widetilde F(u,\mu) = \int_{\R} u \, d\mu + 2\kappa\int_{\R} u^2 \dd .
\end{equation}
In the integral against $\mu$, we use the continuous representative of $u\in H^1(\R)$ so that its values are well defined even on sets of Lebesgue measure zero. Note that, when $\mu_{\sing}=0$, substituting \eqref{eq:mu} into \eqref{eq:EF} recovers $E(u)$ and $F(u)$, respectively.

To verify conservation in the presence of concentrated energy, we use the nonlocal formulation of \eqref{eq:ch}, in which the pressure is given by
\begin{equation}\label{eq:pressure}
    p = \tfrac14 e^{-|\cdot|} * \Big( \mu + (u^2+4\kappa u) \,  dx \Big).
\end{equation}
With this choice of $p$, the equation for $u$ takes the form
\begin{equation}\label{eq:eulerian}
    u_t + \partial_x  \big ( \tfrac12 u^2 + p  \big ) = 0 .
\end{equation}
Moreover, since $\tfrac12 e^{-|x|}$ is the kernel of $(1-\partial_x^2)^{-1}$, identity \eqref{eq:pressure} gives $(1-\partial_x^2)p=u^2+2\kappa u+\tfrac12 u_x^2$ whenever $\mu_{\sing}=0$. For a smooth solution, applying $1-\partial_x^2$ to \eqref{eq:eulerian} then recovers \eqref{eq:ch}. Furthermore, in this smooth setting, we can also use \eqref{eq:eulerian} and the
preceding identity for $p$ to derive a local balance for the energy
density $e=u^2+u_x^2$. Indeed, the two terms in $e$ satisfy (respectively)
\begin{align*}
    (u^2)_t + (u^3)_x  & = u^2 u_x - 2u p_x, 
    \\  (u_x^2)_t + (u u_x^2)_x  & = -u_x^3 - 2u_x p_{xx} = 2u_x(u^2+2\kappa u-p).
\end{align*}
Adding the two identities above and collecting the spatial derivatives, we obtain that 
\[
    e_t + (ue)_x = (u^3 + 2\kappa u^2 - 2up )_x .
\]
Then, for the conservative flow introduced above, the corresponding local balance for the full energy measure $\mu$ (see \eqref{eq:mu}) takes the form
\begin{align}\label{eq:energy-balance}
    \partial_t \mu + \partial_x (u\mu)     =\partial_x \Big( (u^3 + 2 \kappa u^2  - 2up) \, dx\Big),
\end{align}
in the sense of distributions. In particular, when $d\mu=e\,dx$, this reduces to the local balance for $e$ derived above. The next proposition shows that the energy and the cubic Hamiltonian defined in \eqref{eq:EF} are conserved even at times when $\mu$ has a singular part. To prove said conservation for $\widetilde F$, we express $\int_{\R}u\,d\mu$ in Lagrangian coordinates, where $\mu$ is obtained by pushing forward the Lagrangian energy density under the characteristic map.

\begin{proposition}\label{prop:invariants}
For the global conservative solution with initial state $(u_0,\mu_0)$ satisfying \eqref{eq:mu}, it holds that $\widetilde E(t)=\widetilde E(0)$ and $\widetilde F(t)=\widetilde F(0)$ for every $t\ge0$.
\end{proposition}

\begin{proof}
We begin by writing the energy measure in Lagrangian coordinates. For each $\eta\in\R$, let $y(t,\eta)$ denote the position at time $t$ of the characteristic labeled by $\eta$, and let $U(t,\eta)=u(t,y(t,\eta))$ be its velocity, so that $y_t=U$. We also write $H(t,\eta)$ for the cumulative energy up to the label $\eta$, normalized by $H(t,-\infty)=0$.  Then, to recover the energy measure $\mu(t)$ in the spatial variable $x$,
we push forward $H_\eta(t,\eta)\,d\eta$ under the map
$\eta\mapsto y(t,\eta)$. In other words, for every bounded continuous function $k$, we have that
\begin{align}\label{eq:energy-pushforward}
  \int_{\R} k(x)  \,  d\mu(t,x)   =  \int_{\R} k(y(t,\eta))  H_\eta (t,\eta) \deta .
\end{align}
In particular, if $y(t,\cdot)$ is constant on $[a,b]$, then $y(t,\eta)=y(t,a)$ for every $\eta\in[a,b]$, and hence all the corresponding characteristics are at the same spatial point at time $t$. Therefore, by the pushforward identity \eqref{eq:energy-pushforward}, the energy $\int_a^b H_\eta(t,\eta)\deta$ contributes to the mass of $\mu(t)$ at the point $y(t,a)$. Moreover, taking $k=u(t,\cdot)$ expresses the integral $\int_{\R}u\,d\mu$ appearing in \eqref{eq:EF} in terms of $U$ and $H_\eta$. Now, to differentiate said integral in \eqref{eq:EF} with respect to time,  we need to know how $U$ evolves along each characteristic. To this end, note that for a smooth solution, the chain rule, along with the identity $y_t=U$ and \eqref{eq:eulerian}, yields
\[
    U_t(t,\eta) =  (u_t+u u_x)(t,y(t,\eta)) =  -p_x(t,y(t,\eta)).
\]
Now, to express the derivative of the pressure on the right-hand side in Lagrangian coordinates, suppose first that $y(t,\cdot)$ is strictly increasing. In this case, differentiating the kernel in \eqref{eq:pressure} and evaluating at $x=y(t,\eta)$ produces a sign factor which, by strict monotonicity, satisfies
\[
    \operatorname{sgn}\big(y(t,\eta)-y(t,\theta)\big) =  \operatorname{sgn}(\eta-\theta).
\]
To use this sign identity in the formula for the derivative of the pressure, we first rewrite the pressure itself in Lagrangian coordinates. Applying \eqref{eq:energy-pushforward} to the measure term in \eqref{eq:pressure} and changing variables in the remaining integral we obtain that
\[
  p(t,x)=\frac14\int_{\R}e^{-|x-y(t,\theta)|}   \Big(H_\theta+(U^2+4\kappa U)y_\theta\Big)(t,\theta)\,d\theta .
\]
Then, differentiating this expression with respect to $x$, evaluating at $x=y(t,\eta)$, and using the sign identity above gives the following formula for $p_x(t,y(t,\eta))$ in the smooth case, which we use to define $Q(t,\eta)$ for the conservative flow
\[
    Q(t,\eta)  =  - \frac14\int_{\R}\operatorname{sgn}(\eta-\theta)  e^{-|y(t,\eta)-y(t,\theta)|}  \Big(H_\theta+(U^2+4\kappa U)y_\theta\Big)(t,\theta) \,  d\theta .
\]
Note that, since the sign depends only on the order of $\eta$ and $\theta$, this formula also defines $Q$ on intervals where $y(t,\cdot)$ is constant. From now on, we also write $P(t,\eta)=p(t,y(t,\eta))$ for the pressure itself along the characteristic. With this notation, the Lagrangian evolution equations and the two pressure identities used below take the form (see \cite{HR})
\begin{align}
    y_t&=U,   &   U_t&=-Q,   &   H_t&=U^3+2\kappa U^2-2PU, \label{eq:lag}
    \\ P_\eta&=Qy_\eta,   &   Q_\eta&=\bigl(P-\tfrac12 U^2-2\kappa U\bigr)y_\eta -\tfrac12 H_\eta . \label{eq:pressure-label}
\end{align}
To see how \eqref{eq:lag} implies the conservation of $\widetilde E$, it is enough to take $k=1$ in the pushforward identity \eqref{eq:energy-pushforward} and use the normalization of $H$ to obtain
\[
    \widetilde E(t) = \mu(t)(\R)  =   \int_{\R}H_\eta(t,\eta)\deta =  \lim_{R\to+\infty}H(t,R).
\]
On the other hand, for $0\leq t_1<t_2$, integrating the equation for $H$ in
\eqref{eq:lag} in time with $\eta=R$ held fixed yields
\[
    H(t_2,R)-H(t_1,R)  = \int_{t_1}^{t_2} (U^3 + 2\kappa U^2 -  2PU)(t,R)\,dt .
\]
Since $U$ and $P$ are continuous in time with values in $H^1(\R)$, they vanish at infinity for each fixed time, and their supremum norms are uniformly bounded on $[t_1,t_2]$ by Sobolev embedding. Therefore, dominated convergence shows that the integral tends to zero as $R\to+\infty$, which proves that $\widetilde E(t_2)=\widetilde E(t_1)$.

To prove conservation of $\widetilde F$, we use the pushforward formula for $\mu$ in the first term of \eqref{eq:EF} and make the change of variables $x=y(t,\eta)$ in the second, from where we get that
\begin{equation}\label{eq:Flag}
  \widetilde F  =  \int_{\R}U H_\eta\deta +  2\kappa\int_{\R}  U^2 y_\eta  \deta .
\end{equation}
In particular, the first integral includes the contribution of $H_\eta$ on the set where $y_\eta=0$, and hence accounts for the singular part of the energy measure.

It is worth pointing out that the time regularity needed to differentiate \eqref{eq:Flag} follows from the Lagrangian construction. Indeed, writing $\mathrm{Id}(\eta)=\eta$ and setting
\[
  V  =  \{v\in C_b(\R):v_\eta\in L^2(\R)\},   \qquad   \|v\|_V  =  \|v\|_{L^\infty}+\|v_\eta\|_{L^2},
\]
where $C_b(\R)$ denotes the space of bounded continuous functions, we have, for every $T>0$,
\[
  (y-\mathrm{Id},U,H)\in C^1([0,T];V\times H^1(\R)\times V), \qquad P,Q\in C([0,T];H^1(\R)).
\]
It follows that the first integral in \eqref{eq:Flag} is an $L^2$ pairing of two functions that are continuously differentiable in time. For the second integral, we write
\[
  \int_{\R} U^2 y_\eta  \deta  =  \int_{\R} U^2\deta  +  \int_{\R} U^2 (y-\mathrm{Id})_\eta\deta .
\]
The first term on the right is the squared $L^2$ norm of $U$, and the second is again a differentiable $L^2$ pairing, since Sobolev embedding gives that $U\mapsto U^2$ is continuously differentiable from $H^1(\R)$ to $L^2(\R)$.

Then, by \eqref{eq:lag} and the algebra property of $H^1(\R)$, we also have that $H_t\in H^1(\R)$. Thus, after differentiating \eqref{eq:Flag}, we may integrate the term $U(H_t)_\eta$ by parts and substitute the evolution equations to obtain
\begin{align*}
 \frac{d\widetilde F}{dt} &  =   \int_{\R}\Big(U_tH_\eta+U(H_t)_\eta  +  4\kappa U U_ty_\eta+2\kappa U^2(y_t)_\eta\Big)\deta
 \\  & = - \int_{\R}  QH_\eta\deta -  \int_{\R}U_\eta(U^3  + 2\kappa U^2  - 2PU)\deta -  4\kappa\int_{\R}UQ y_\eta\deta  +2\kappa\int_{\R}U^2U_\eta\deta .
\end{align*}
Note that the two terms involving $2\kappa U^2U_\eta$ cancel, and the cubic term in the second integral also vanishes, since $\int_{\R}U^3U_\eta\deta=\frac14\int_{\R}(U^4)_\eta\deta=0$. For the remaining term involving $P$, integration by parts along with the identity $P_\eta=Qy_\eta$ give
\[
  2  \int_{\R}  P U U_\eta\deta =  -  \int_{\R}P_\eta U^2\deta = - \int_{\R}  Q U^2 y_\eta \deta .
\]
Substituting this expression into the right-hand side of $\tfrac{d\widetilde{F}}{dt}$ and then using \eqref{eq:pressure-label} to rewrite the resulting integrand, we find that
\begin{align*}
 \frac{d\widetilde F}{dt}  &  = - \int_{\R} Q \Big(H_\eta+(U^2+4\kappa U)  y_\eta \Big) \deta
 \\ & = -2\int_{\R}Q(Py_\eta-Q_\eta)\deta  =  \int_{\R}(Q^2-P^2)_\eta\deta =  0 ,
\end{align*}
having used, in last equality, the fact that $P^2,Q^2\in W^{1,1}(\R)$ and hence both vanish at infinity. Therefore,  $\widetilde F(t)=\widetilde F(0)$ for every $t\ge0$, concluding the proof of the proposition.
\end{proof}

For the stability argument we apply Proposition  \ref{prop:invariants} to the initial state associated with $u_0\in H^1(\R)$. Since its energy measure has no singular part, the conserved values are $E_0=E(u_0)$ and $F_0=F(u_0)$. At any later time, decomposing $\mu(t)$ as in \eqref{eq:mu} therefore gives
\begin{equation}\label{eq:energy-corrections}
  E_0-E(u(t))  =  \mu_{\sing}(t)(\R),   \qquad F_0 - F(u(t))  =   \int_{\R}   u(t,x)  \, d\mu_{\sing} (t) (x).
\end{equation}
In particular, setting $M=\sup_{x\in\R}u(t,x)$, we obtain that
\begin{equation}\label{eq:scalar-bounds}
  E(u(t))   \leq E_0,   \qquad M E(u(t)) - F(u(t))  \leq M E_0-F_0,  \qquad t\ge0,
\end{equation}
where first inequality follows from the positivity of $\mu_{\sing}(t)$. For the second bound, we subtract the two identities in \eqref{eq:energy-corrections} after multiplying the first by $M$, from where we obtain that
\[
  ME_0  -  F_0 - \Big(ME(u(t)) - F(u(t))\Big) =  \int_{\R} \big(M - u(t,x)\big) \, d\mu_{\sing}(t)(x) \ge0 .
\]
The last inequality follows from $u(t,x)\leq M$ for every $x\in\R$ and the nonnegativity of $\mu_{\sing}(t)$. These bounds are precisely those needed in \eqref{eq:sequence-bounds} of Proposition  \ref{prop:height} for profiles evaluated at arbitrary times, with $E_n$ and $F_n$ taken from the corresponding initial data.








\subsection{The solitary cuspon}\label{sec:profile}

We now examine the solitary wave profile $\phi_c$ for fixed $\kappa<0$ and $c>0$. On the right half-line, $\phi_c$ decreases from $c$ to $0$. Taking the negative square root in \eqref{eq:first} and separating variables from the crest, we obtain that 
\begin{align}\label{eq:inverse}
  x = \int_{\phi_c(x)}^c \frac{1}{s} \sqrt{\frac{c-s}{c-2\kappa-s}}  \ds .
\end{align}
Note that the right-hand side is strictly decreasing as a function of its lower endpoint, equals zero when that endpoint is $c$, and tends to $+\infty$ as the endpoint approaches $0$ from above. Indeed, near $s=0$ the integrand behaves like $\sqrt{c/(c-2\kappa)}/s$. Consequently, \eqref{eq:inverse} determines a unique value $\phi_c(x)\in(0,c)$ for every $x>0$. Finally, using the fact that $\phi_c$ is even, we also obtain the profile on the left half-line by replacing $x$ with $-x$.

On the other hand, differentiating \eqref{eq:inverse} with respect to $x$ gives
\begin{align}\label{eq:flank}
  \phi_c'(x) = - \phi_c(x) \sqrt{\frac{c - 2\kappa -  \phi_c(x)}{c - \phi_c(x)}},  \qquad  x>0 .
\end{align}
To describe the behavior near the crest, set $d=c-\phi_c(x)$. Changing variables in \eqref{eq:inverse}, we find that, as $d\to0$ (recall that $\kappa<0$), 
\[
  x  =  \int_0^d \frac{\sqrt{r}}{(c - r)\sqrt{r - 2\kappa}} \, dr  =  \frac{2}{3c\sqrt{-2\kappa}}  \,  d^{3/2}   \big (1+O(d) \big ).
\]
Inverting this relation gives the first expansion below, and substituting it into \eqref{eq:flank} gives the second. Using evenness and setting $B=(3c\sqrt{-2\kappa}/2)^{2/3}$, we obtain, as $x\to0$,
\begin{align}\label{eq:cusp}
  c - \phi_c(x) = B|x|^{2/3}  +  O(|x|^{4/3}),\qquad   \phi_c'(x)  = - \frac{2B}{3} \sgn(x) |x|^{-1/3}  \big ( 1 + O(|x|^{2/3}) \big ).
\end{align}
It is worth stressing that, from the above calculations, it follows in particular that the derivative is square integrable near the crest since $\int_0^1 x^{-2/3}\dd<\infty$. At infinity, from \eqref{eq:flank} and the fact that $\phi_c(x)\to0$ we infer that 
\[
  - \frac{\phi_c'(x)}{\phi_c(x)} \longrightarrow \sqrt{\frac{c - 2 \kappa}{c}} \qquad\text{as} \ \, x  \to + \infty.
\]
Thus, for sufficiently large $x$, we have that $-\phi_c'/\phi_c\ge\frac12\sqrt{(c-2\kappa)/c}$. Integrating this lower bound yields exponential decay of $\phi_c$. Moreover, the ratio $-\phi_c'/\phi_c$ stays bounded for large $x$, so $\phi_c'$ also decays exponentially. These facts, along with \eqref{eq:cusp} and evenness of the profile, yield $\phi_c\in H^1(\R)$.

We now specialize to $\kappa=-3c/2$ to verify \eqref{eq:explicit}. First of all, for $x>0$ (recall from \eqref{eq:explicit} that $q(x)=\tanh^{2/3}(\tfrac{x}{2})$), direct calculations with the explicit profile show that
\[
    q' =   \frac{1 - q^3}{3\sqrt q},   \qquad  c - \phi_c = \frac{3cq}{1 + q + q^2},  \qquad  \frac{c-2\kappa-\phi_c}{c-\phi_c}  = \frac{(1+q)^2}{q}.
\]
Moreover, logarithmic differentiation yields
\[
    \frac{d}{dx}\log\phi_c  = -  \left(\frac2{1-q}+\frac{1+2q}{1+q+q^2}\right) \frac{1-q^3}{3\sqrt q} =  - \frac{1+q}{\sqrt q}.
\]
Comparing the last two displays shows that the explicit profile satisfies \eqref{eq:flank}. It also takes the value $c$ at the origin, so separation of variables gives \eqref{eq:inverse}. Therefore, uniqueness in \eqref{eq:inverse} identifies the proposed profile with $\phi_c$ for $x>0$. Finally, the case $x<0$ follows by evenness.

\begin{figure}
  \centering
  \includegraphics[width=0.7\textwidth]{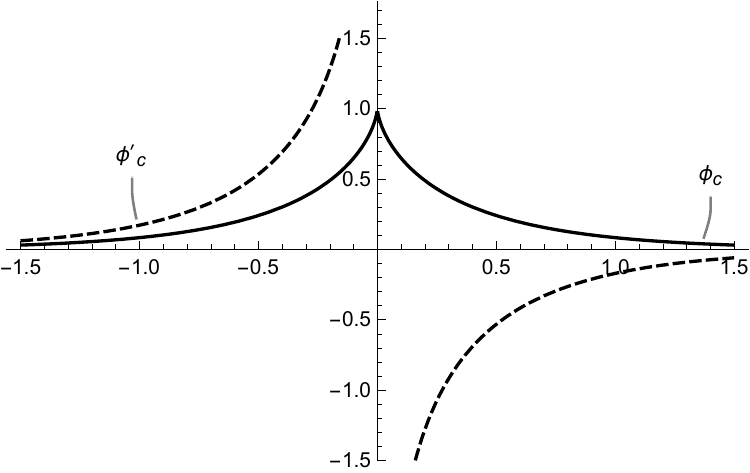}
  \caption{The solitary cuspon $\phi_c$ (solid) and its derivative $\phi_c'$ (dashed) for $c=1$ and $\kappa=-3/2$.} \label{fig:cuspon}
\end{figure}

Now, we return to the general case $\kappa<0$, $c>0$. On either open half-line, differentiation of \eqref{eq:first} gives 
\begin{align}\label{eq:second}
  2(c-\phi_c)\phi_c'' =  (\phi_c')^2 + 2(c - 2\kappa)\phi_c-3\phi_c^2 .
\end{align}
Combining this identity with \eqref{eq:first}, we infer that
\[
   \phi_c-\phi_c''=\kappa \left(\frac{c^2}{(c-\phi_c)^2}-1\right),\qquad x \neq 0 .
\]
In particular, we infer that the momentum density is nonzero on each open half-line. This gives the property used in the introduction (see \eqref{eq:cuspon-pairing}), since the momentum pairs nontrivially with test functions supported strictly to one side of the cusp (compare with \eqref{eq:CS-identity} for the peakon).

Now, to verify the traveling-wave equation across the cusp, we turn to the nonlocal formulation \eqref{eq:pressure}-\eqref{eq:eulerian} and identify the pressure profile corresponding to
$u(t,x)=\phi_c(x-ct)$. To this end, set $P_c=c\phi_c-\frac12\phi_c^2$, so that $\frac12\phi_c^2+P_c=c\phi_c$, and hence, by \eqref{eq:cusp}, $P_c'=(c-\phi_c)\phi_c'=O(|x|^{1/3})$ near zero. Moreover, on each open half-line, \eqref{eq:second} gives
\[
 P_c''  = (c-\phi_c)  \phi_c''  -  (\phi_c')^2  =  (c-2\kappa) \phi_c -  \tfrac32\phi_c^2  - \tfrac12(\phi_c')^2 .
\]
Note that the right-hand side is locally integrable because $\phi_c'$ is locally square integrable. Since $P_c$ is continuous and $P_c'$ has trace zero from both sides, integration by parts on the two half-lines gives the same expression for $P_c''$ in the sense of distributions. It follows that,
\begin{align}\label{eq:pressure-profile}
  (1-\partial_x^2)P_c  =  \phi_c^2 + 2\kappa\phi_c + \tfrac12(\phi_c')^2   \quad\text{in} \quad \mathcal D'(\R), \ \qquad \hbox{and}  \qquad  \tfrac12\phi_c^2 + P_c  = c\phi_c .
\end{align}
In particular, substituting $u(t,x)=\phi_c(x-ct)$ and $p(t,x)=P_c(x-ct)$ into \eqref{eq:eulerian} turns the left-hand side of said equation into
\[
  \partial_x \Big (-c\phi_c(x-ct)  +  \tfrac12\phi_c(x-ct)^2 + P_c(x-ct) \Big ).
\]
However, by the second identity in \eqref{eq:pressure-profile}, the expression inside the parentheses is identically zero, so \eqref{eq:eulerian} holds across the crest in the sense of distributions.

To verify the conservative energy balance \eqref{eq:energy-balance}, we observe that in the moving frame, the flux on the left-hand side of \eqref{eq:energy-balance} is $(\phi_c-c)(\phi_c^2+(\phi_c')^2)$. By \eqref{eq:first} and the definition of $P_c$, it satisfies
\[
  (\phi_c-c)\big(\phi_c^2  + (\phi_c')^2\big)  =  2(\phi_c-c)\phi_c^2+2\kappa\phi_c^2  =  \phi_c^3  + 2\kappa\phi_c^2 - 2P_c\phi_c .
\]
Both sides define locally integrable functions, so their equality away from the crest is also an equality of distributions on $\R$. Then, taking the distributional derivative, we obtain the conservative energy balance \eqref{eq:energy-balance} across the crest. We return to this traveling wave at the end of the stability proof, where we show that it coincides with the conservative solution starting from the profile $\phi_c$.

\begin{remark}\label{rem:background}
We stress that Theorem \ref{thm:stability} also gives orbital stability for $\kappa>0$ and $c<0$. Indeed, it is enough to notice that, if $u$ solves the Camassa-Holm equation with parameter $\kappa$, then so does $v(t,x)=-u(t,-x)$ with parameter $-\kappa$. Note that the energy measure is also reflected under $x\mapsto-x$. Moreover, the kernel in \eqref{eq:pressure} is even, so the transformed pressure is $p(t,-x)$. Thus, the transformation preserves the conservative evolution and the $H^1$ distance modulo translations, and takes a cuspon of speed $c$ with a sharp maximum to a cuspon of speed $-c$ with a sharp minimum. Therefore, Theorem \ref{thm:stability} holds for cuspons on a zero background whenever $c\kappa<0$. Note that for a cuspon with a sharp minimum, the translation in \eqref{eq:orbital} may be chosen at any point of minimum.

More generally, suppose $w$ solves the equation with parameter $\kappa$ on a constant background $A$. To reduce to zero background, define
\[
    v(t,x)=w(t,x+At)-A .
\]
Then, direct substitution gives
\[
  v_t-v_{txx}  + 2(\kappa+A)v_x + 3v v_x  =  2v_xv_{xx}  + v v_{xxx}.
\]
Thus the parameter for $v$ is $\kappa+A$, and a solitary wave of speed $C$ for $w$ has speed $C-A$ for $v$. Applying the theorem to $v$, with the preceding reflection when $C<A$, therefore gives orbital stability in $A+H^1(\R)$ whenever
\[
    (C-A)(\kappa+A)  <  0 .
\]
We point out that here the conservative flow on $A+H^1(\R)$ is obtained from that of $v$ by the inverse change of variables. At each time, subtracting the common background and translating both functions preserve their $H^1$ distance. Finally, note that in the dispersionless equation ($\kappa=0$), the explicit case $2(\kappa+A)=-3(C-A)$ reduces to $A=3C$.
\end{remark}













\section{Two estimates for the maximum}\label{sec:estimates}

Following Constantin and Strauss \cite{CS}, we seek an upper bound for $F(u)$ in terms of $E(u)$ and the maximum $M$ of $u$. Compared to \cite{CS}, the dispersion term in $F(u)$ changes the coefficient of $u^2$ in $ME(u)-F(u)$ from $M-u$ to $M-2\kappa-u$. In our present case, we complete a square (see  \eqref{eq:square} and compare to \eqref{eq:signed-profile}) and integrate the mixed term on each side of a point where $u=M$. The resulting boundary term is given by
\begin{align}\label{eq:G}
   G(M)  =  4\int_0^M s\sqrt{(M-s)(M-2\kappa-s)} \ds,  \qquad  M \ge 0 .
\end{align}
The next lemma makes this calculation precise by expressing $ME(u)-F(u)-G(M)$ as the integral of a square, which gives the desired upper bound \[
F(u)\leq ME(u)-G(M).
\]
Note that, when $\kappa=0$, the square root in \eqref{eq:G} reduces to $M-s$, so that $G(M)=\frac23 M^3$, recovering the Constantin-Strauss inequality for peakons. From now on, we write $E_c=E(\phi_c)$ and $F_c=F(\phi_c)$ for the energy and cubic Hamiltonian of the cuspon $\phi_c$, respectively.

\begin{lemma}\label{lem:square}
Suppose that $u\in H^1(\R)$ and that $M=\sup_{x\in\R}u(x)>0$. Let $\xi$ be any point at which $u(\xi)=M$. Let $\sigma_\xi(x)=1$ for $x<\xi$, and $\sigma_\xi(x)=-1$ for $x>\xi$. Then, 
\begin{align}
 M E(u)  -  F(u)-G(M)  =  \int_{\R} \left(\sqrt{M-u}\,u_x  -  \sigma_\xi u\sqrt{M - 2\kappa-u}\right)^2\dd .  \label{eq:square}
\end{align}
In particular $F_c=cE_c-G(c)$.
\end{lemma}

\begin{proof}
First of all, since each $H^1$ function has a continuous representative vanishing at $\pm\infty$, its maximum is attained. Now, by direct maniulations, using the definitions in  \eqref{eq:functionals}, we get that
\[
 M E(u) - F(u)  =  \int_{\R}\Big((M -u) u_x^2  + u^2(M - 2\kappa - u)\Big)\dd .
\]
To integrate the mixed term in \eqref{eq:square}, we factor out $-2\sigma_\xi$ on each side of $\xi$ and use the chain rule to write $u u_x\sqrt{(M-u)(M-2\kappa-u)}$ as a derivative. To this end, for $r\leq M$, we set
\[
  J_M(r)  =  \int_0^r s\sqrt{(M-s) (M-2\kappa-s)}\,ds .
\]
On the range of $u$, we have that $|J_M'(u)|\leq C|u|$, with $C$ depending only on $M$, $\kappa$ and $\nL{u}{\infty}$. Therefore, \[
|(J_M(u))_x|\leq C|u u_x|\in L^1(\R).
\]
On the other hand, a direct application of the chain rule gives
\begin{align*}
    \int_{-\infty}^{\xi}u u_x\sqrt{(M-u)(M-2\kappa-u)}\dd &=J_M(M)-J_M(0)=J_M(M),
\end{align*}
and \begin{align*}
  \int_{\xi}^{\infty}  u u_x \sqrt{(M - u)(M - 2\kappa - u)}\dd  &  =  J_M(0) - J_M(M)  = - J_M(M).
\end{align*}
Multiplication by $2\sigma_\xi$ in the mixed term thus yields $4J_M(M)=G(M)$. This concludes the proof of  \eqref{eq:square}. For $u=\phi_c$ and $\xi=0$, \eqref{eq:flank} and evenness give
\[
  \sqrt{c  - \phi_c}  \,  \phi_c'  = \sigma_0\phi_c\sqrt{c - 2\kappa - \phi_c} \quad \text{a.e. on} \ \, \R .
\]
Thus the square in \eqref{eq:square} vanishes at the profile.
\end{proof}

\begin{lemma}\label{lem:energy}
The function $G$ is strictly convex on $[0,\infty)$ and
\begin{align}\label{eq:Ec}
  G'(c) = E_c = 4 \int_0^c \sqrt{s(s-2\kappa)} \ds,    \qquad    F_c = 4\int_0^c s\sqrt{s(s-2\kappa)}  \ds>0 .
\end{align}
\end{lemma}

\begin{proof}
In fact, changing variables in the integral in \eqref{eq:G} gives
\[
  G(M)=4\int_0^M (M-s)\sqrt{s(s-2\kappa)}\ds .
\]
In particular, we have that
\begin{align}\label{eq:Gder}
  G'(M)  = 4\int_0^M\sqrt{s(s-2\kappa)} \ds,     \qquad  G''(M)=4\sqrt{M(M-2\kappa)} .
\end{align}
For the energy of the wave use the variable $s=c-\phi_c(x)$ for $x>0$. Then, by \eqref{eq:flank}, \[
\dfrac{ds}{dx}=(c-s)\sqrt{(s-2\kappa)/s}.
\]
Then, it follows that
\begin{align*}
 E_c & = 2  \int_0^c \bigg((c-s)^2+(c-s)^2\frac{s-2\kappa}{s}\bigg) \frac{1}{c-s}\sqrt{\frac{s}{s-2\kappa}}\,ds
 \\  & = 2 \int_0^c(c-s)\left(\sqrt{\frac{s}{s-2\kappa}}+ \sqrt{\frac{s-2\kappa}{s}}\right)\ds 
 \\ &  = 4\int_0^c(c-s)\frac{d}{ds}\sqrt{s(s-2\kappa)}\ds = 4 \int_0^c\sqrt{s(s-2\kappa)}\ds ,
\end{align*}
where the last equality follows by integration by parts, since the boundary term $(c-s)\sqrt{s(s-2\kappa)}$ vanishes at both endpoints. Comparing the resulting integral with \eqref{eq:Gder} gives $E_c=G'(c)$. Recalling that, by Lemma  \ref{lem:square}, we have that $F_c=cE_c-G(c)$, we hence conclude that $F_c=cG'(c)-G(c)$. Finally, substituting the integral expressions for $G'(c)$ and $G(c)$ gives
\[
    F_c = 4\int_0^c s\sqrt{s(s-2\kappa)}\ds > 0,
\]
as claimed in \eqref{eq:Ec}. The proof is complete.
\end{proof}

The identities $G'(c)=E_c$ and $G(c)=cE_c-F_c$ show that the tangent line to $G$ at $c$, evaluated at $M$, is $ME_c-F_c$. Then, for $M\ge0$ we write the difference between $G$ and this tangent line as
\[
    R_c(M)  = G(M) - G(c) - G'(c)(M-c)  =  G(M) - ME_c  + F_c .
\]
In particular, $R_c(c)=0$ by definition. On the other hand, since $G$ is differentiable and strictly convex (see Lemma  \ref{lem:energy}), its graph lies strictly above its tangent line at $c$ for every $M \neq  c$, and hence $R_c(M)>0$ whenever $M \neq  c$. In the peakon case $\kappa=0$, this difference is $\frac23(M-c)^2(M+2c)$, the expression that controls $M-c$ in the Constantin-Strauss argument (see \eqref{eq:peakon-height}).

Now, recalling that, for $M>0$, Lemma  \ref{lem:square} gives $G(M) \leq ME(u)-F(u)$, and hence, subtracting the tangent line on both sides, we conclude that
\begin{align}\label{eq:tangent}
    0   \leq R_c(M)   \leq M \big (E(u) - E_c \big )  -   \big (F(u) - F_c \big ).
\end{align}
Then, observe that, for a conservative solution, \eqref{eq:scalar-bounds} bounds the right-hand side above by $M(E_0-E_c)-(F_0-F_c)$. By the energy bound and Sobolev embedding we obtain that $M \leq C\sqrt{E_0}$. Thus, $M$ stays bounded as $E_0$ approaches $E_c$, and the right-hand side is small whenever $E_0$ and $F_0$ are close to $E_c$ and $F_c$, respectively. Since $R_c$ is continuous and vanishes only at $c$, the smallness of $R_c(M)$ then forces $M$ to be close to $c$.

To identify the profile after translating a point of maximum to the origin, we also need the integral of the square in \eqref{eq:square} to be small. For a conservative solution, \eqref{eq:scalar-bounds} bounds this integral by $ME_0-F_0-G(M)$. The next proposition estimates this quantity alongside $M-c$. Its sequential formulation lets us apply the estimates to solutions evaluated at arbitrary times, with $E_n$ and $F_n$ denoting the corresponding initial values.

\begin{proposition}\label{prop:height}
Let $u_n\in H^1(\R)$ and put $M_n=\sup_{\R}u_n$. Suppose there are numbers $E_n\to E_c$ and $F_n\to F_c$ with
\begin{align}\label{eq:sequence-bounds}
    E(u_n)   \leq E_n,   \qquad    M_n E(u_n)-F(u_n)  \leq M_n E_n-F_n .
\end{align}
Then $M_n\to c$ and
\begin{align}\label{eq:vanish}
    M_n E_n-F_n-G(M_n)\longrightarrow 0 .
\end{align}
Moreover, if $u(t)$ is the conservative solution with initial data $u_0=\phi_c+h$, where $\nH{h}\le\delta$ and $\delta$ is sufficiently small, then
\begin{align}\label{eq:height}
   |\max_{\R}u(t)-c| \leq C\delta,\qquad \  0 \leq M E_0-F_0-G(M) \leq C\delta^2, \qquad \ M=\max_{\R}u(t),\quad t\ge0 ,
\end{align}
where $C$ depends only on $\kappa,c$.
\end{proposition}

\begin{proof}
In fact, since $F_n\to F_c$ and $F_c>0$ by \eqref{eq:Ec}, we have that $F_n>0$ for all sufficiently large $n$. Now, if $u_n\le0$ on $\R$, then $M_n=0$ because $u_n$ vanishes at infinity. Moreover, \eqref{eq:functionals} and $\kappa<0$ give $F(u_n)\le0$. However, if that was the case, the second inequality in \eqref{eq:sequence-bounds} would then imply that $F_n \leq F(u_n)\le0$, which is a contradiction. Consequently, $M_n>0$, and Sobolev embedding together with \eqref{eq:sequence-bounds} gives
\[
    M_n \leq \nL{u_n}{\infty}    \leq   C\sqrt{E_n}.
\]
In particular, the sequence $(M_n)$ is bounded. Combining \eqref{eq:tangent} with \eqref{eq:sequence-bounds}, we therefore obtain that
\[
    0   \leq R_c(M_n)   \leq M_n (E_n - E_c) - (F_n - F_c)   \longrightarrow 0 .
\]
By continuity of $R_c$, every limit point of $M_n$ must be a zero of $R_c$. Since $c$ is its only zero, we conclude that $M_n\to c$. Substituting the limits of $M_n$, $E_n$, and $F_n$ into the left-hand side of \eqref{eq:vanish} gives $cE_c-F_c-G(c)=0$, as required.

Now, for the estimates in \eqref{eq:height}, we use the stationarity of $cE-F$ at the cuspon profile $\phi_c$. More precisely, set \[
    S_c(v) = cE(v) - F(v) =  \int_{\R} \Big((c-v)v_x^2  + (c-2\kappa-v) v^2\Big)\dd .
\]
The part of $S_c(\phi_c+h)-S_c(\phi_c)$ that is linear in $h$ is
\[
    \int_{\R} \Big( 2(c-2\kappa) \phi_c  -  3\phi_c^2  -  (\phi_c')^2\Big)h\dd   +  2\int_{\R}(c-\phi_c)\phi_c' h_x \dd .
\]
To see that this expression vanishes, first take $h\in C_c^\infty(\R)$. For $\varepsilon>0$, integrating by parts on $(-\infty,-\varepsilon)$ and $(\varepsilon,\infty)$ yields
\begin{align*}
 2\int_{|x|>\varepsilon}(c-\phi_c)\phi_c' h_x\dd & =2(c-\phi_c)\phi_c'h\Big|_{x=-\varepsilon} -2(c-\phi_c)\phi_c'h\Big|_{x=\varepsilon} 
 \\ & +2\int_{|x|>\varepsilon} \Big((\phi_c')^2-(c-\phi_c)\phi_c''\Big)h\dd .
\end{align*}
Now, \eqref{eq:cusp} gives that $(c-\phi_c)\phi_c'=O(|x|^{1/3})$ near the origin, so both boundary terms vanish as $\varepsilon\downarrow0$. Moreover, by \eqref{eq:second} we know that $(c-\phi_c)\phi_c''$ is locally integrable. Hence, letting $\varepsilon\to0$ and substituting into the linear term, we obtain
\begin{align*}
    &\int_{\R} \Big(2(c - 2\kappa)\phi_c  -  3\phi_c^2  -  (\phi_c')^2\Big)h\dd  +  2\int_{\R}(c-\phi_c)\phi_c' h_x\dd
   \\ &\qquad=\int_{\R} \Big(2(c - 2\kappa)  \phi_c - 3\phi_c^2 + (\phi_c')^2 - 2(c-\phi_c)\phi_c''\Big)h\dd =0,
\end{align*}
where the last equality follows from \eqref{eq:second}. Note also that the above linear functional is continuous on $H^1$ by Sobolev embedding, and hence this vanishing extends to every $h\in H^1$ by density.

Now, since the linear term vanishes, $S_c(\phi_c+h)-S_c(\phi_c)$ consists only of quadratic and cubic terms in $h$. Collecting these terms we obtain \begin{align*}
    S_c(\phi_c + h)  -  S_c(\phi_c)  =  \int_{\R}\Big((c - \phi_c)h_x^2 + (c-2\kappa-3\phi_c)h^2  -  2\phi_c' h h_x\Big) \dd  -  \int_{\R}(h^3 + h h_x^2)\dd .
\end{align*}
Notice that the coefficients of $h_x^2$ and $h^2$ in the first integral are bounded. For the mixed term, H\"older's inequality and Sobolev embedding give
\[
    \left|\int_{\R}\phi_c' h h_x\dd\right|    \leq \nL{\phi_c'}{2}\nL{h}{\infty}\nL{h_x}{2}  \leq C\nH{h}^2 .
\]
The cubic terms are bounded by $\nL{h}{\infty}\nH{h}^2$ and hence by $C\nH{h}^3$. Consequently, using that $S_c(\phi_c)=G(c)$ and $\nH{h}\le\delta\le1$, we obtain the first estimate below, whereas the second follows by expanding the squared $H^1$ norm of $\phi_c+h$.
\begin{align}
    |S_c(\phi_c+h)-G(c)|& \leq C(\delta^2+\delta^3) \leq C'\delta^2, \label{eq:action}
    \\  |E(\phi_c+h)-E_c|  &   \leq  2\sqrt{E_c}\,\delta+\delta^2 . \label{eq:energy-initial}
\end{align}
Then, since $F_0=cE_0-S_c(\phi_c+h)$ and $F_c=cE_c-G(c)$, the bounds in \eqref{eq:action} and \eqref{eq:energy-initial} together imply, in particular, that $|F_0-F_c| \leq C\delta$.

Now, for the bounds in \eqref{eq:height}, note that the estimates in \eqref{eq:action} and \eqref{eq:energy-initial}, along with \eqref{eq:scalar-bounds}, allow us to apply the first part of the proposition to conclude that $c/2<M<3c/2$ uniformly in time for sufficiently small $\delta$. Indeed, by contradiction, if this bound failed, we could choose initial perturbations of size $\delta_n\to0$ and times $t_n$ at which the corresponding maxima $M_n$ lie outside $(c/2,3c/2)$. By \eqref{eq:scalar-bounds}, the profiles at those times satisfy \eqref{eq:sequence-bounds} with $E_n$ and $F_n$ given by the corresponding initial values. Since these values converge to $E_c$ and $F_c$ as $\delta_n\to0$, the first part of the proposition gives $M_n\to c$, which is a contradiction.

We now use this localization to obtain a quantitative estimate for $M-c$. Indeed, from \eqref{eq:Gder} we have, in particular, that
\[
  G''(s)  \ge  \lambda  := 4 \sqrt{(c/2)(c/2-2\kappa)}  > 0,   \qquad \hbox{for any } \, s \in [c/2,3c/2].
\]
Since $R_c(c)=R_c'(c)=0$ and $R_c''=G''$, Taylor's formula about $c$ then yields $R_c(M)\ge\frac12\lambda(M-c)^2$. Combining this lower bound with \eqref{eq:tangent} and \eqref{eq:scalar-bounds}, and then using \eqref{eq:action} and \eqref{eq:energy-initial}, we conclude that
\begin{align*}
    \dfrac12 \lambda (M-c)^2  &  \leq  \big (cE_0-F_0-G(c) \big ) + (M-c)(E_0-E_c)
    \\ &  \leq C\delta^2 + C\delta|M-c|  \leq C'\delta^2 + \tfrac14\lambda(M-c)^2 .
\end{align*}
Absorbing the last term gives $|M-c| \leq C\delta$, which is the first bound in \eqref{eq:height}. For the second bound, we use the identity
\[
 M E_0-F_0-G(M)  =  cE_0-F_0-G(c)+(M-c)(E_0-E_c)-R_c(M).
\]
Since $R_c(M)\ge0$, the right-hand side is bounded above by $C\delta^2+C\delta|M-c| \leq C'\delta^2$. Finally, the lower bound $ME_0-F_0-G(M)\ge0$ follows from \eqref{eq:square} and \eqref{eq:scalar-bounds}. The proof is complete.
\end{proof}













\section{Proof of orbital stability}\label{sec:stability}

We are now in a position to complete the proof of Theorem  \ref{thm:stability}. The remaining step is to pass from the convergence of the maxima to $c$, established in Proposition  \ref{prop:height}, to the convergence of the profiles themselves to $\phi_c$ in $H^1(\R)$. To this end, we translate a point of maximum of each profile to the origin and use \eqref{eq:vanish} to pass to the limit in \eqref{eq:square}.

\begin{lemma}\label{lem:compact}
Let $u_n,E_n,F_n$ satisfy the hypotheses of Proposition  \ref{prop:height}. For large $n$, choose any $\xi_n$ such that $u_n(\xi_n)=\max_{\R}u_n$. Then, 
\[
  \nH{u_n(\cdot + \xi_n)  -  \phi_c}\longrightarrow0,  \qquad E_n - E(u_n) \longrightarrow 0 .
\]
\end{lemma}

\begin{proof}
In fact, write $v_n(x)=u_n(x+\xi_n)$ and start with an arbitrary subsequence. Since $\nH{v_n}^2 \leq E_n$ and $E_n\to E_c$, we may extract a further subsequence converging weakly in $H^1(\R)$ to a function $v$. We retain the index $n$ for this subsequence. Moreover, for all $x,y\in\R$, we have that
\[
 |v_n(x) - v_n(y)|   \leq  \sqrt{|x-y|} \, \nL{v_n'}{2}  \leq \sqrt{|x-y|} \, \sqrt{E_n}.
\]
On the other hand, by Sobolev embedding, this sequence is also uniformly bounded in $L^\infty(\R)$. Together with the equicontinuity estimate above, this allows us to apply the Arzel\`a-Ascoli theorem on compact intervals and take a diagonal subsequence. Then, the resulting local uniform limit agrees with the weak limit $v$. Since $v_n(0)=M_n\to c$ by Proposition  \ref{prop:height}, we conclude that $v(0)=c$. Moreover, $v_n(x) \leq M_n$ for every $x$, so $v(x) \leq c$ on $\R$.

To pass to the limit in the square identity \eqref{eq:square}, define the error
\[
 g_n=\sqrt{M_n-v_n}\,v_n' -\sigma_0 v_n\sqrt{M_n-2\kappa-v_n}.
\]
Indeed, applying \eqref{eq:square} to $u_n$ at the maximum $\xi_n$ and translating by $\xi_n$, we conclude that
\[
    0 \leq \nL{g_n}{2}^2  =  M_n E(u_n)-F(u_n)-G(M_n)  \leq M_n E_n - F_n - G(M_n) \longrightarrow  0,
\]
where the inequality and the limit follow from \eqref{eq:sequence-bounds} and \eqref{eq:vanish}, respectively.

On the other hand, on any compact interval $I$, the convergence of $M_n$, along with the uniform convergence of $v_n$ and the elementary inequality $|\sqrt a-\sqrt b| \leq |a-b|^{1/2}$, imply that
\[
     \big \|\sqrt{M_n-v_n}-\sqrt{c-v} \big \|_{L^\infty(I)} \le\Big(|M_n-c|+\|v_n-v\|_{L^\infty(I)}\Big)^{1/2} \longrightarrow0.
\]
Since $v_n'\rightharpoonup v'$ in $L^2(I)$, it follows that $\sqrt{M_n-v_n}\,v_n'\rightharpoonup\sqrt{c-v}\,v'$ in $L^2(I)$. Moreover, the second term in the definition of $g_n$ converges strongly in $L^2(I)$ by local uniform convergence of $v_n$ and $M_n\to c$. Since $g_n\to0$ in $L^2(\R)$, its weak limit in $L^2(I)$ is zero, and since $I$ was arbitrary, we conclude that
\begin{equation}\label{eq:limit}
    \sqrt{c-v}\,v' =  \sigma_0 v\sqrt{c-2\kappa-v} \quad  \text{a.e. on} \ \,  \R .
\end{equation}

Now, to divide by $\sqrt{c-v}$ in \eqref{eq:limit}, we first need to check that this factor is positive almost everywhere. Indeed, first of all, since $v'\in L^2(\R)$, it is finite almost everywhere, so the left-hand side of \eqref{eq:limit} vanishes almost everywhere on $\{v=c\}$. On the other hand, on that same set, the right-hand side has absolute value $c\sqrt{-2\kappa}>0$ almost everywhere. Since \eqref{eq:limit} holds almost everywhere, the set $\{v=c\}$ must have measure zero. Note also that, since $v(0)=c>0$ and $v$ is continuous, it is positive near the origin. Then, let $(0,b)$ be the maximal interval to the right of zero on which $v$ stays positive. On this interval $\sigma_0=-1$, so \eqref{eq:limit} implies $v'<0$ almost everywhere. By absolute continuity on compact intervals, $v$ is therefore strictly decreasing, and hence, in particular, \[
0<v(x)<c \qquad \hbox{for} \qquad 0<x<b.
\]
We may now separate variables in \eqref{eq:limit}. For $0<r<x<b$, this gives
\[
    x-r = \int_{v(x)}^{v(r)} \frac{1}{s}\sqrt{\frac{c-s}{c-2\kappa-s}}\ds.
\]
Letting $r\to0$ and using $v(r)\to c$, we recover \eqref{eq:inverse} with $v$ in place of $\phi_c$. Now, if $b$ were finite, then continuity and maximality of $(0,b)$ would give $v(b)=0$, but then, the integral in \eqref{eq:inverse} would diverge as $x\to b$, a contradiction. Hence $b=\infty$, and the uniqueness in \eqref{eq:inverse} gives $v=\phi_c$ on the right half-line. Applying the same argument to $x\mapsto v(-x)$ gives $v=\phi_c$ on the left half-line as well.

Having identified the weak limit, we now use the energy bound to obtain strong convergence. Indeed, by weak lower semicontinuity and \eqref{eq:sequence-bounds}, we infer that
\[
    E_c=\nH{v}^2 \le\liminf_n\nH{v_n}^2 \le\limsup_n\nH{v_n}^2 \le\lim_n E_n=E_c ,
\]
and hence, $\nH{v_n}^2\to E_c$. Finally, recalling that $v_n$ also converges weakly to $\phi_c$ in $H^1(\R)$, we have in particular that $\langle v_n,\phi_c\rangle_{H^1}\to E_c$, and therefore \[
  \nH{v_n-\phi_c}^2  =  \nH{v_n}^2+E_c  -  2\langle v_n,\phi_c\rangle_{H^1}\longrightarrow0.
\]
Moreover, translation invariance of $E$ gives also that $E_n-E(u_n)=E_n-\nH{v_n}^2\to0$. Since we started with an arbitrary subsequence, both conclusions hold for the full sequence.
\end{proof}

The preceding lemma shows that profiles with energy and cubic Hamiltonian close to $E_c$ and $F_c$, respectively, are close
in $H^1(\R)$ to a translate of the cuspon. At fixed energy $E_c$, this has a variational interpretation, since $F_c$ is the largest possible value of $F$. Indeed, suppose that $E(u)=E_c$ and set $M=\sup_{\R}u$. If $M>0$, then Lemma  \ref{lem:square} gives
\[
    F(u)   \leq M E_c - G(M) = F_c - R_c(M)  \leq F_c .
\]
Note that, if $M=0$, then $u\le0$, which in turn implies that $F(u)\le0<F_c$. Thus, $\phi_c$ attains the maximum of $F$ among functions with energy $E_c$.

Now let $(u_n)$ be a sequence with $E(u_n)=E_c$ and $F(u_n)\to F_c$. It satisfies \eqref{eq:sequence-bounds} with $E_n=E_c$ and $F_n=F(u_n)$. Lemma  \ref{lem:compact} therefore shows that $u_n$ converges to $\phi_c$ in $H^1$ after translating a maximum of each $u_n$ to the origin. In particular, applying this conclusion to the constant sequence $u_n=u$ shows that every maximizer is a translate of $\phi_c$.

\medskip 

\begin{proof}[Proof of Theorem  \ref{thm:stability}]
By translation invariance we may assume that $\nH{u_0-\phi_c}<\delta$. Then, the estimates \eqref{eq:action}-\eqref{eq:energy-initial} yield $|E_0-E_c|+|F_0-F_c| \leq C\delta$. By Proposition  \ref{prop:height}, the maximum is positive and attained at every time for sufficiently small $\delta$. Now, by contradiction, suppose that there were a number $\eps_0>0$, initial functions $u_{0,n}$ converging to $\phi_c$ in $H^1$, times $t_n\ge0$, and points $\xi_n$ of maximum of $u_n(t_n)$ such that
\[
    \nH{u_n(t_n,\cdot+\xi_n)-\phi_c}\ge\eps_0 .
\]
Then, by \eqref{eq:scalar-bounds}, the functions $u_n(t_n)$ satisfy \eqref{eq:sequence-bounds} with $E_n=E(u_{0,n})\to E_c$ and $F_n=F(u_{0,n})\to F_c$. Thus, Lemma  \ref{lem:compact} yields the desired contradiction. It follows that, for any $\eps>0$, we can simply take the initial perturbation sufficiently small so that the $H^1$ distance is less than $\eps/2$ at every time and for every choice of a point of maximum, and hence, the supremum in \eqref{eq:orbital} is at most $\eps/2<\eps$. This concludes the proof of Theorem  \ref{thm:stability}.

Finally, for completeness, we also verify that the conservative solution with initial data $u_0=\phi_c$ is exactly the traveling wave $u(t,x)=\phi_c(x-ct)$. In particular, this gives that the full energy measure of this conservative solution is given at every time by the translated density $(\phi_c^2+(\phi_c')^2)(x-ct)\,dx$, as noted in the introduction. Indeed, applying Lemma  \ref{lem:compact} to the constant sequence given by the profile at any fixed time (that is, $u_n=u(t,\cdot)$ for every $n$), with $E_n=E_c$ and $F_n=F_c$, shows that $u(t)$ is a translate of $\phi_c$ and $E(u(t))=E_c$. Then, it follows from \eqref{eq:energy-corrections} that the singular part is $\mu_{\sing}(t)=0$. Consequently, the pressure $p$ defined in \eqref{eq:pressure} satisfies $(1-\partial_x^2)p=u^2+2\kappa u+\tfrac12 u_x^2$. Comparing with \eqref{eq:pressure-profile}, we see that $p$ is the same translate of $P_c$, and hence $\tfrac12 u^2+p=cu$. Therefore, equation  \eqref{eq:eulerian} reduces to $u_t+cu_x=0$, whose solution with initial trace $\phi_c$ is $\phi_c(\cdot-ct)$. Then, to see that this identity holds at every time, we use the continuity of the conservative trajectory in distributions. Indeed, for $\psi\in C_c^\infty(\R)$, the change of variables $x=y(t,\eta)$ from Section  \ref{sec:conservation} yields
\[
    \int_{\R} u(t,x) \psi(x) \dd  =  \int_{\R} U(t,\eta) \psi(y(t,\eta))  y_\eta(t,\eta) \deta .
\] 
On any compact time interval, the integrand vanishes outside a fixed bounded interval in $\eta$, since $\psi$ has compact support and $y(t,\eta)-\eta$ is uniformly bounded there. Consequently, the integral is continuous in $t$, since $U$ and $y-\mathrm{Id}$ depend continuously on time in the supremum norm, while $y_\eta-1$ depends continuously on time in $L^2$. Thus the traveling-wave identity holds at every time.
\end{proof}

\subsection*{Acknowledgements}

The author is grateful to Dmitry Pelinovsky for suggesting this problem, for helpful discussions, comments, and for carefully reading the manuscript.



\begin{thebibliography}{99}

\bibitem{BCZ} A. Bressan, G. Chen and Q. Zhang,
\emph{Uniqueness of conservative solutions to the Camassa-Holm equation via characteristics},
Discrete Contin. Dyn. Syst. \textbf{35} (2015), 25-42.
\href{https://doi.org/10.3934/dcds.2015.35.25}{doi:10.3934/dcds.2015.35.25}.

\bibitem{BC} A. Bressan and A. Constantin,
\emph{Global conservative solutions of the Camassa-Holm equation},
Arch. Ration. Mech. Anal. \textbf{183} (2007), 215-239.
\href{https://doi.org/10.1007/s00205-006-0010-z}{doi:10.1007/s00205-006-0010-z}.

\bibitem{CLWX} R. M. Chen, W. Lian, D. Wang and R. Xu,
\emph{A rigidity property for the Novikov equation and the asymptotic
stability of peakons},
Arch. Ration. Mech. Anal. \textbf{241} (2021), 497-533.
\href{https://doi.org/10.1007/s00205-021-01658-z}{doi:10.1007/s00205-021-01658-z}.

\bibitem{CH} R. Camassa and D. D. Holm,
\emph{An integrable shallow water equation with peaked solitons},
Phys. Rev. Lett. \textbf{71} (1993), 1661-1664.
\href{https://doi.org/10.1103/PhysRevLett.71.1661}{doi:10.1103/PhysRevLett.71.1661}.

\bibitem{ConstantinG} A. Constantin,
\emph{Existence of permanent and breaking waves for a shallow water equation: a geometric approach},
Ann. Inst. Fourier (Grenoble) \textbf{50} (2000), 321-362.

\bibitem{CE} A. Constantin and J. Escher,
\emph{Global existence and blow-up for a shallow water equation},
Ann. Scuola Norm. Sup. Pisa Cl. Sci. (4) \textbf{26} (1998), 303-328.

\bibitem{CL} A. Constantin and D. Lannes,
\emph{The hydrodynamical relevance of the Camassa-Holm and Degasperis-Procesi equations},
Arch. Ration. Mech. Anal. \textbf{192} (2009), 165-186.

\bibitem{CMWeak} A. Constantin and L. Molinet,
\emph{Global weak solutions for a shallow water equation},
Comm. Math. Phys. \textbf{211} (2000), 45-61.
\href{https://doi.org/10.1007/s002200050801}{doi:10.1007/s002200050801}.

\bibitem{CMSolitons} A. Constantin and L. Molinet,
\emph{Orbital stability of solitary waves for a shallow water equation},
Phys. D \textbf{157} (2001), 75-89.
\href{https://doi.org/10.1016/S0167-2789(01)00298-6}{doi:10.1016/S0167-2789(01)00298-6}.

\bibitem{CS} A. Constantin and W. A. Strauss,
\emph{Stability of peakons},
Comm. Pure Appl. Math. \textbf{53} (2000), 603-610.

\bibitem{CSSolitons} A. Constantin and W. A. Strauss,
\emph{Stability of the Camassa-Holm solitons},
J. Nonlinear Sci. \textbf{12} (2002), 415-422.
\href{https://doi.org/10.1007/s00332-002-0517-x}{doi:10.1007/s00332-002-0517-x}.

\bibitem{ConstantinGerstner} A. Constantin,
\emph{On the deep water wave motion},
J. Phys. A \textbf{34} (2001), 1405-1417.
\href{https://doi.org/10.1088/0305-4470/34/7/313}{doi:10.1088/0305-4470/34/7/313}.

\bibitem{EMSolitary} K. El Dika and L. Molinet,
\emph{Exponential decay of $H^1$-localized solutions and stability of the train of $N$ solitary waves for the Camassa-Holm equation},
Philos. Trans. Roy. Soc. A \textbf{365} (2007), 2313-2331.
\href{https://doi.org/10.1098/rsta.2007.2011}{doi:10.1098/rsta.2007.2011}.

\bibitem{EMMulti} K. El Dika and L. Molinet,
\emph{Stability of multipeakons},
Ann. Inst. H. Poincar\'e Anal. Non Lin\'eaire \textbf{26} (2009), 1517-1532.
\href{https://doi.org/10.1016/j.anihpc.2009.02.002}{doi:10.1016/j.anihpc.2009.02.002}.

\bibitem{EMAnti} K. El Dika and L. Molinet,
\emph{Stability of multi antipeakon-peakons profile},
Discrete Contin. Dyn. Syst. Ser. B \textbf{12} (2009), 561-577.
\href{https://doi.org/10.3934/dcdsb.2009.12.561}{doi:10.3934/dcdsb.2009.12.561}.

\bibitem{FKZ} M. C. Ferreira, R. A. Kraenkel and A. I. Zenchuk,
\emph{Soliton-cuspon interaction for the Camassa-Holm equation},
J. Phys. A: Math. Gen. \textbf{32} (1999), 8665-8670.
\href{https://doi.org/10.1088/0305-4470/32/49/307}{doi:10.1088/0305-4470/32/49/307}.

\bibitem{GG} S. T. Galtung and K. Grunert,
\emph{Stumpons are non-conservative traveling waves of the Camassa-Holm equation},
Phys. D \textbf{433} (2022), 133196.
\href{https://doi.org/10.1016/j.physd.2022.133196}{doi:10.1016/j.physd.2022.133196}.

\bibitem{GLW} Y. Gao, H. Liu and T. K. Wong,
\emph{Stability of peakons of the Camassa-Holm equation beyond wave breaking},
J. Math. Phys. \textbf{63} (2022), 121503.
\href{https://doi.org/10.1063/5.0110552}{doi:10.1063/5.0110552}.

\bibitem{GrunertCuspon} K. Grunert,
\emph{Solutions of the Camassa-Holm equation with accumulating breaking times},
Dyn. Partial Differ. Equ. \textbf{13} (2016), 91-105.
\href{https://doi.org/10.4310/DPDE.2016.v13.n2.a1}{doi:10.4310/DPDE.2016.v13.n2.a1}.

\bibitem{GrunertHolden} K. Grunert and H. Holden,
\emph{The general peakon-antipeakon solution for the Camassa-Holm equation},
J. Hyperbolic Differ. Equ. \textbf{13} (2016), 353-380.
\href{https://doi.org/10.1142/S0219891616500119}{doi:10.1142/S0219891616500119}.

\bibitem{GHRNonzero} K. Grunert, H. Holden and X. Raynaud,
\emph{Global conservative solutions to the Camassa-Holm equation for initial data with nonvanishing asymptotics},
Discrete Contin. Dyn. Syst. \textbf{32} (2012), 4209-4227.
\href{https://doi.org/10.3934/dcds.2012.32.4209}{doi:10.3934/dcds.2012.32.4209}.

\bibitem{GLMY} Z. Guo, X. Liu, L. Molinet and Z. Yin,
\emph{Ill-posedness of the Camassa-Holm and related equations in the critical space},
J. Differential Equations \textbf{266} (2019), 1698-1707.

\bibitem{HR} H. Holden and X. Raynaud,
\emph{Global conservative solutions of the generalized hyperelastic-rod wave equation},
J. Differential Equations \textbf{233} (2007), 448-484.
\href{https://doi.org/10.1016/j.jde.2006.09.007}{doi:10.1016/j.jde.2006.09.007}.
Equation and theorem numbers refer to the
\href{https://www.math.ntnu.no/conservation/2006/018.pdf}{authors' preprint}.

\bibitem{HRCH} H. Holden and X. Raynaud,
\emph{Global conservative solutions of the Camassa-Holm equation - a Lagrangian point of view},
Comm. Partial Differential Equations \textbf{32} (2007), 1511-1549.
\href{https://doi.org/10.1080/03605300601088674}{doi:10.1080/03605300601088674}.

\bibitem{ILO} R. Ivanov, T. Lyons and N. Orr,
\emph{Camassa-Holm cuspons, solitons and their interactions via the dressing method},
J. Nonlinear Sci. \textbf{30} (2020), 225-260.
\href{https://doi.org/10.1007/s00332-019-09572-1}{doi:10.1007/s00332-019-09572-1}.

\bibitem{KL} H. Kalisch and J. Lenells,
\emph{Numerical study of traveling-wave solutions for the Camassa-Holm equation},
Chaos Solitons Fractals \textbf{25} (2005), 287-298.
\href{https://doi.org/10.1016/j.chaos.2004.11.024}{doi:10.1016/j.chaos.2004.11.024}.

\bibitem{KMOrbital} B. Khorbatly and L. Molinet,
\emph{On the orbital stability of the Degasperis-Procesi antipeakon-peakon profile},
J. Differential Equations \textbf{269} (2020), 4799-4852.
\href{https://doi.org/10.1016/j.jde.2020.03.045}{doi:10.1016/j.jde.2020.03.045}.

\bibitem{KMAsymptotic} B. Khorbatly,
\emph{Asymptotic stability of the Degasperis-Procesi antipeakon-peakon profile},
Nonlinear Anal. Real World Appl. \textbf{64} (2022), 103428.
\href{https://doi.org/10.1016/j.nonrwa.2021.103428}{doi:10.1016/j.nonrwa.2021.103428}.

\bibitem{KZ} R. A. Kraenkel and A. Zenchuk,
\emph{Camassa-Holm equation: transformation to deformed sinh-Gordon equations, cuspon and soliton solutions},
J. Phys. A \textbf{32} (1999), 4733-4747.
\href{https://doi.org/10.1088/0305-4470/32/25/313}{doi:10.1088/0305-4470/32/25/313}.

\bibitem{LPSmooth} S. Lafortune and D. E. Pelinovsky,
\emph{Stability of smooth solitary waves in the $b$-Camassa-Holm equation},
Phys. D \textbf{440} (2022), 133477.
\href{https://doi.org/10.1016/j.physd.2022.133477}{doi:10.1016/j.physd.2022.133477}.

\bibitem{LPInstability} S. Lafortune and D. E. Pelinovsky,
\emph{Spectral instability of peakons in the $b$-family of the Camassa-Holm equations},
SIAM J. Math. Anal. \textbf{54} (2022), 4572-4590.

\bibitem{LenellsCH} J. Lenells,
\emph{Traveling wave solutions of the Camassa-Holm equation},
J. Differential Equations \textbf{217} (2005), 393-430.
\href{https://doi.org/10.1016/j.jde.2004.09.007}{doi:10.1016/j.jde.2004.09.007}.

\bibitem{LenellsClass} J. Lenells,
\emph{Classification of traveling waves for a class of nonlinear
wave equations},
J. Dynam. Differential Equations \textbf{18} (2006), 381--391.
\href{https://doi.org/10.1007/s10884-006-9009-2}{doi:10.1007/s10884-006-9009-2}.

\bibitem{LinLiu} Z. Lin and Y. Liu,
\emph{Stability of peakons for the Degasperis-Procesi equation},
Comm. Pure Appl. Math. \textbf{62} (2009), 125-146.
\href{https://doi.org/10.1002/cpa.20239}{doi:10.1002/cpa.20239}.

\bibitem{LLQ} X. Liu, Y. Liu and C. Qu,
\emph{Stability of peakons for the Novikov equation},
J. Math. Pures Appl. \textbf{101} (2014), 172-187.
\href{https://doi.org/10.1016/j.matpur.2013.05.007}{doi:10.1016/j.matpur.2013.05.007}.

\bibitem{LockePelinovsky} S. Locke and D. E. Pelinovsky,
\emph{On smooth and peaked travelling waves in a local model for shallow water waves},
J. Fluid Mech. \textbf{1004} (2025), A1.
\href{https://doi.org/10.1017/jfm.2024.1118}{doi:10.1017/jfm.2024.1118}.

\bibitem{LockePelinovskyBabenko} S. Locke and D. E. Pelinovsky,
\emph{Peaked Stokes waves as solutions of Babenko's equation},
Appl. Math. Lett. \textbf{161} (2025), 109359.
\href{https://doi.org/10.1016/j.aml.2024.109359}{doi:10.1016/j.aml.2024.109359}.

\bibitem{MolinetSurvey} L. Molinet,
\emph{On well-posedness results for Camassa-Holm equation on the line: a survey},
J. Nonlinear Math. Phys. \textbf{11} (2004), 521-533.
\href{https://doi.org/10.2991/jnmp.2004.11.4.8}{doi:10.2991/jnmp.2004.11.4.8}.

\bibitem{MolinetCH} L. Molinet,
\emph{A Liouville property with application to asymptotic stability for the Camassa-Holm equation},
Arch. Ration. Mech. Anal. \textbf{230} (2018), 185-230.
\href{https://doi.org/10.1007/s00205-018-1243-3}{doi:10.1007/s00205-018-1243-3}.

\bibitem{MolinetDP} L. Molinet,
\emph{A rigidity result for the Holm-Staley $b$-family of equations with application to the asymptotic stability of the Degasperis-Procesi peakon},
Nonlinear Anal. Real World Appl. \textbf{50} (2019), 675-705.
\href{https://doi.org/10.1016/j.nonrwa.2019.06.004}{doi:10.1016/j.nonrwa.2019.06.004}.

\bibitem{MolinetAnti} L. Molinet,
\emph{Asymptotic stability for some non positive perturbations of the Camassa-Holm peakon with application to the antipeakon-peakon profile},
Int. Math. Res. Not. IMRN \textbf{2020} (2020), 7908-7943.
\href{https://doi.org/10.1093/imrn/rny224}{doi:10.1093/imrn/rny224}.

\bibitem{NP} F. Natali and D. E. Pelinovsky,
\emph{Instability of $H^1$-stable peakons in the Camassa-Holm equation},
J. Differential Equations \textbf{268} (2020), 7342-7363.

\bibitem{NPW} F. Natali, D. E. Pelinovsky and S. Wang,
\emph{Instability of the peaked travelling wave in a local model
for shallow water waves},
J. Nonlinear Waves \textbf{1} (2025), e10.
\href{https://doi.org/10.1017/jnw.2025.10011}{doi:10.1017/jnw.2025.10011}.

\bibitem{Novikov} V. Novikov,
\emph{Generalizations of the Camassa-Holm type equation},
J. Phys. A \textbf{42} (2009), 342002.

\bibitem{PalaciosNovikov} J. M. Palacios,
\emph{Asymptotic stability of peakons for the Novikov equation},
J. Differential Equations \textbf{269} (2020), 7750-7791.
\href{https://doi.org/10.1016/j.jde.2020.05.039}{doi:10.1016/j.jde.2020.05.039}.

\bibitem{PalaciosTrains} J. M. Palacios,
\emph{Orbital and asymptotic stability of a train of peakons for the Novikov equation},
Discrete Contin. Dyn. Syst. \textbf{41} (2021), 2475-2518.
\href{https://doi.org/10.3934/dcds.2020372}{doi:10.3934/dcds.2020372}.

\bibitem{ParkerCuspon} A. Parker,
\emph{Cusped solitons of the Camassa-Holm equation. I. Cuspon solitary wave and antipeakon limit},
Chaos Solitons Fractals \textbf{34} (2007), 730-739.
\href{https://doi.org/10.1016/j.chaos.2007.01.033}{doi:10.1016/j.chaos.2007.01.033}.

\bibitem{PV} E. J. Parkes and V. O. Vakhnenko,
\emph{Explicit solutions of the Camassa-Holm equation},
Chaos Solitons Fractals \textbf{26} (2005), 1309-1316.
\href{https://doi.org/10.1016/j.chaos.2005.03.011}{doi:10.1016/j.chaos.2005.03.011}.

\bibitem{QZ} Z. J. Qiao and G. P. Zhang,
\emph{On peaked and smooth solitons for the Camassa-Holm equation},
Europhys. Lett. \textbf{73} (2006), 657-663.
\href{https://doi.org/10.1209/epl/i2005-10453-y}{doi:10.1209/epl/i2005-10453-y}.

\end{thebibliography}
\end{document}